\documentclass[11pt,a4paper]{article}
\usepackage{bm}
\usepackage{tikz}
\usepackage{pgf}
\usepackage[top=2.5cm, bottom=2.5cm, left=3cm, right=3cm]{geometry} 
\usepackage{indentfirst}
\usepackage{graphicx}
\usepackage{graphics}
\usepackage{bm}
\usepackage{listings}
\usepackage{amsmath}
\usepackage{setspace}
\usepackage{indentfirst}
\usepackage{caption}
\usepackage{multirow}
\usepackage{lipsum,multicol}
\usepackage{pdfpages}
\usepackage{float}

\usepackage{amsthm}
\usepackage{pdfpages}
\usepackage{url}
\usepackage{colortbl}
\usepackage{epsfig}
\usepackage{epstopdf}
\usetikzlibrary{shapes.geometric, arrows}
\usepackage{fancyhdr}
\usepackage{tikz}
\usetikzlibrary{shapes.geometric, arrows}
\usepackage{amssymb}
\usepackage{latexsym}
\usepackage{verbatim}
\usepackage[numbers,sort&compress]{natbib}
\usepackage{booktabs}
\usepackage[ruled,vlined,linesnumbered]{algorithm2e}
\usepackage{makecell}

\usepackage{hyperref}
\hypersetup{
    colorlinks=true,
    linkcolor=blue,
    filecolor=magenta,
    urlcolor=cyan,
    citecolor = cyan,
    }

\allowdisplaybreaks[4]

\newcommand{\inner}[1]{\left\langle #1 \right\rangle}
\newcommand{\norm}[1]{\left\Vert #1\right\Vert}
\newcommand{\bb}[1]{\mathbb{#1}}

\newcommand{\ca}[1]{\mathcal{#1}}
\newcommand{\tr}[0]{\mathrm{tr}}

\newcommand{\tp}{^\top}
\newcommand{\A}{\ca{A}}
\newcommand{\K}{\ca{K}}
\newcommand{\C}{\ca{H}}
\newcommand{\X}{{\mathbb{R}^{n\times p}_{\leq r}}}
\newcommand{\N}{\mathcal{N}}

\newcommand{\Rn}{\mathbb{R}^n}
\newcommand{\Rnp}{\mathbb{R}^{n\times p}}

\newcommand{\Rm}{\mathbb{R}^m}

\newtheorem{theo}{Theorem}[section]
\newtheorem{lem}[theo]{Lemma}
\newtheorem{prop}[theo]{Proposition}

\newtheorem{coro}[theo]{Corollary}

\newtheorem{defin}[theo]{Definition}
\newtheorem{rmk}[theo]{Remark}
\newtheorem{assumpt}[theo]{Assumption}

\usepackage[figuresright]{rotating}
\usepackage{pdflscape}

\usepackage{caption}
\usepackage{longtable}
\usepackage{appendix}

\numberwithin{equation}{section}

\usepackage{array}

\newcommand{\ssp}[1]{{\left( #1 \right)}}
\newcommand{\mmp}[1]{{\left[ #1 \right]}}
\newcommand{\llp}[1]{{\left\{ #1 \right\}}}
\newcommand{\nnp}[1]{{\left\| #1 \right\|}}
\newcommand{\bmt}[1]{{\begin{bmatrix} #1 \end{bmatrix}}}
\newcommand{\bal}{\begin{aligned}}
\newcommand{\eal}{\end{aligned}}
\usepackage{subcaption}
\usepackage{lineno}

\newcommand{\dist}[1]{{\mathrm{dist}\left( #1 \right)}}
\newcommand{\rank}[1]{{\mathrm{rank}\left( #1 \right)}}
\newcommand{\diag}[1]{{\mathrm{diag}\left( #1 \right)}}

\begin{document}
\title{Exact Smooth Penalty Method for Bounded-Rank Optimization Problem Coupled with Equality Constraints}
\author{Jiaqi Wang\thanks{
  State Key Laboratory of Scientific and Engineering Computing,
  Academy of Mathematics and Systems Science,
  Chinese Academy of Sciences, and University of Chinese Academy
  of Sciences, Beijing, China \url{wangjiaqi@lsec.cc.ac.cn}} \and Nachuan Xiao\thanks{School of Data Science, The Chinese University of Hong Kong, Shenzhen, Guangdong, China \url{xncxy@cuhk.edu.cn}} \and Xin Liu\thanks{State Key Laboratory of Scientific and Engineering Computing, Academy of Mathematics and Systems Science, Chinese Academy of Sciences, and University of Chinese Academy of Sciences, Beijing, China \url{liuxin@lsec.cc.ac.cn}}}

\maketitle
\begin{abstract}
In this paper, we consider a class of coupled constrained optimization problems characterized by both a rank constraint and general equality constraints. We extend the constraint dissolving approach, which was previously applicable only to problems constrained by convex sets, to nonconvex bounded-rank sets, thereby enabling its application to these coupled constraint optimization problems. For the coupled problem, we propose a practical constraint dissolving function (CDF). This function enables direct application of any pure bounded-rank optimization solver without modification. Under appropriate assumptions, we establish the equivalence between the first-order stationary points of the original constrained problem and those of its transformed CDF counterpart. We focus on the projected gradient descent method and conduct a comprehensive theoretical analysis, proving that the iterative sequences accumulate to P-stationary points, which represent the strongest stationary property attainable for general closed sets. Extensive numerical experiments demonstrate that the proposed approach outperforms existing methods, exhibiting significant advantages in both computational efficiency and problem applicability.
\end{abstract}

\section{Introduction}
\label{sec:INTRO}

In this paper, we consider the following coupled constrained optimization problem,
\[\label{eq:ccop}\tag{CCOP}
\bal
\min_{X\in\Rnp}\quad &f(X)\\
\mathrm{s.t.}\quad &\mathrm{rank}(X)\leq r,\\
&h(X) = 0,
\eal
\]
where \(f\) is a smooth objective function and \(h: \mathbb{R}^{n \times p} \to \mathbb{R}^m\) denotes the equality constraint mapping. Moreover, the rank upper bound satisfies \(r \ll \min(n,p)\).

Bounded-rank optimization in the form of \eqref{eq:ccop} has extensive applications across machine learning~\cite{koren2009matrix}, signal processing~\cite{chi2019nonconvex}, scientific computing~\cite{halko2011finding}, data analysis~\cite{udell2019why}, system identification~\cite{markovsky2008structured}, and large language model adaptation~\cite{hu2022lora}. In these applications, complex constraints related to bounded-rank requirements frequently arise, making the study of the canonical coupled constraint problem \eqref{eq:ccop} of crucial practical significance. We now present several examples.

\paragraph{Spherical Data Fitting}
In data science, obtaining a low-rank approximation for normalized data points is an important step. Specifically, a bounded-rank version of the approximation problem studied in \cite{chu2005low} is the following optimization model:
\[\bal
\min_{X \in \mathbb{R}^{n \times p}} \quad &\|X - A\|_F^2\\
\mathrm{s.t.} \quad &\rank{X} \leq r,\\
&\diag{XX\tp} - \mathbf{1}_n = 0,
\eal\]
where $A$ refers to the original real data matrix, and each row of matrix $A$ is a data point with unit length.

\paragraph{Graph Similarity Measuring}
In chemical structure comparison, biological data analysis, and web search, measuring the similarity of two graphs is a fundamental task \cite{cason2013iterative}. Given a matrix $X\in\Rnp$ where each entry evaluates the connection between two nodes in different graphs, we aim to explore the low-rank structure of the similarity matrix to reduce computational cost. The measuring problem can be formulated as
\[\bal
\min_{X \in \mathbb{R}^{n \times p}} \quad &-\tr\ssp{X\tp (\mathcal{L}\circ\mathcal{L})(X)}\\
\mathrm{s.t.} \quad &\rank{X} \leq r,\\
&\nnp{X}_F^2 - 1 = 0,
\eal\]
where $\mathcal{L}: \mathbb{R}^{n \times p} \to \mathbb{R}^{n \times p}$ is a linear operator (which is called a Blondel GSim iterative operator \cite{cason2013iterative}). This problem falls within the scope of \eqref{eq:ccop}, where the constraint $\nnp{X}_F^2 - 1$ normalizes the similarity matrix to a unit Frobenius norm. Meanwhile, the rank constraint captures the essential structural information among graphs via projection onto a low-dimensional subspace.

\paragraph{International Migration Stock Estimation}
Estimating international migration stock is critical for understanding global migration patterns. The problem structure presents three key characteristics: inherent data missingness, the row-sum constraint (or together with the column sum constraint) derived from national statistics, and assumed low-rank features motivated by geography, economy, and history \cite{abel2013estimating, abel2019bilateral}. The core goal is to leverage observed data, marginal constraints, and low-rank attributes to impute missing values and construct a complete, interpretable migration matrix. The optimization problem can be generally formulated as
\[\bal
\min_{X \in \Rnp} \quad &\frac{1}{2}\|M \odot (X - R)\|_F^2\\
\mathrm{s.t.} \quad &\rank{X} \leq r,\\
&X\mathbf{1}_p = b.
\eal\]
Here, $X$ denotes the complete migration matrix to be estimated. $R$ represents the observed migration matrix, where all missing entries are set to zero. $M$ is the binary observation mask: $M_{ij} = 1$ indicates an observed entry, and $M_{ij} = 0$ indicates a missing entry. $b \in \mathbb{R}^n$ stands for the row sum vector, which reflects the total immigrant population of each destination country. In practical applications, additional regularization terms can be added to the objective function to achieve better generalization performance. Here, the cited demographic studies concern stock-based flow estimation; the displayed low-rank reconstruction problem is an illustrative relaxation that does not enforce nonnegativity.

\paragraph{Image Denoising}
Image denoising is a crucial process in digital image processing \cite{gu2014weighted}. Its primary objective is to derive clean, high-quality, low-rank images from corrupted noisy input data. The denoising algorithm uses known clean pixel regions to more effectively estimate and fix corrupted parts. It then reconstructs a more accurate version of the original image. The optimization problem can be generally formulated as
\[\bal
\min_{X \in \mathbb{R}^{n \times p}} \quad &\frac{1}{2}\|X - I^{\mathrm{cor}}\|_F^2\\
\mathrm{s.t.} \quad &\rank{X} \leq r,\\
&X_{ij} - I^{\mathrm{clean}}_{ij} = 0, \quad (i,j) \in \Omega.
\eal\]
Here, $X$ represents the clean image matrix, $I^{\mathrm{cor}}$ designates the corrupted input image, $I^{\mathrm{clean}}$ indicates the known clean pixel values, and $\Omega$ is an index set. The fixed-pixel equalities represent additional side information in this model.

\subsection{Related Work}

As demonstrated, bounded-rank optimization problems with coupled equality constraints appear in numerous practical scenarios. In this subsection, we review the main research directions that have emerged to address bounded-rank optimization problems and discuss their limitations when confronted with the coupled problem~\eqref{eq:ccop}, motivating the need for a new methodology.

We distinguish M-stationarity (Mordukhovich or limiting stationarity), B-stationarity (regular or Bouligand stationarity), and P-stationarity (proximal stationarity), defined using the limiting, regular, and proximal normal cones, respectively~\cite{rockafellar1998variational,mordukhovich2006variational,poliquin2000local,olikier2024projected}. In general, P-stationarity implies B-stationarity, which implies M-stationarity.

\textbf{Projection-based methods.} Projection-based methods optimize over general closed (possibly nonconvex) constraint sets by alternating between gradient steps and projections onto the feasible set~\cite{schneider2015convergence}. Recent relevant advancements include an apocalypse-free first-order bounded-rank optimization algorithm~\cite{olikier2022apocalypse} that addresses convergence pathologies on nonconvex sets, and convergence guarantees for projected gradient descent (PGD) over general closed sets~\cite{olikier2024projected}. Under the assumptions in~\cite{olikier2024projected}, PGD accumulation points are B-stationary for continuously differentiable objectives and P-stationary when the gradient is locally Lipschitz continuous. Thus, PGD already has P-stationarity guarantees under suitable conditions, but its practical use depends critically on the computability of projections onto the feasible set. For the pure bounded-rank set $\{X \mid \operatorname{rank}(X) \leq r\}$, the projection can be efficiently implemented via the truncated singular value decomposition (SVD)~\cite{eckart1936approximation}. However, when additional equality constraints are present, the projection onto the coupled feasible set $\{X \mid \operatorname{rank}(X) \leq r, \, h(X)=0\}$ becomes computationally challenging and the feasible geometry is significantly more complex~\cite{boumal2023introduction,levin2023finding}, even when the equality constraints are simple~\cite{cason2013iterative}. Consequently, projection-based methods that are effective in the pure bounded-rank setting do not directly extend to the coupled-constrained scenario~\cite{mishra2012fixed}.

\textbf{Factorization methods.} Factorization methods represent the matrix variable as $X = UV^\top$ ($U\in\mathbb{R}^{n\times r}$, $V\in\mathbb{R}^{p\times r}$), which is a widely adopted technique in low-rank optimization and matrix completion \cite{srebro2005maximum,jain2013low,bhojanapalli2016global,burer2003nonlinear,chi2019nonconvex}. This factorization eliminates the explicit rank constraint, converting the original problem into an unconstrained (or simply constrained) optimization over factor matrices. By working directly with $U$ and $V$, these methods avoid the computational burden of singular value decomposition, making them particularly appealing for large-scale problems. When equality constraints are enforced, factorization-based methods encounter significant challenges \cite{li2023simplex,waldspurger2020rank}, even though they can be transformed into an optimization problem with only the equality constraint $h(UV^\top)=0$. Specialized modifications to the parameterization can simplify particular constraints~\cite{li2023simplex}, but the geometry of the resulting problem requires a separate analysis. More critically, two fundamental issues arise from this factorization. First, the factorization $X = UV^\top$ is not unique: the same matrix $X$ corresponds to infinitely many factor pairs $(U, V)$ via the transformation $(U, V) \mapsto (UR, VR^{-\top})$ for any invertible $R \in \mathbb{R}^{r \times r}$. This non-uniqueness introduces redundant degrees of freedom in the factor space, which can create a continuum of local minima that correspond to the same matrix and complicate the optimization landscape. Second, the stationary conditions in factor space involve gradients with respect to $U$ and $V$ coupled through the chain rule and do not reduce to the stationary conditions of the original problem in $X$. Consequently, the algorithm can converge to points that are stationary in $(U,V)$-space but not stationary for the original matrix problem \cite{journee2010low,levin2025effect}, in contrast to the pure bounded-rank setting where benign global geometry has been established under certain conditions \cite{ge2016matrix,ge2017no}. In particular, first-order stationarity in the factors need not imply M-, B-, or P-stationarity of the corresponding matrix at rank-deficient points~\cite{levin2025effect}. For the pure bounded-rank problem, second-order stationary factor pairs yield P-stationary matrices under the assumptions in~\cite{ha2020equivalence}.

\textbf{Riemannian optimization methods.} Riemannian optimization methods regard the fixed-rank set $\{X \mid \rank{X} = r\}$ as a smoothly embedded manifold, utilizing Riemannian gradients, retractions, and vector transports~\cite{absil2008optimization,edelman1998geometry,absil2012projection}. The Manopt toolbox~\cite{boumal2014manopt} offers a practical implementation framework encompassing the fixed-rank matrix manifold. Such approaches admit first- and second-order stationarity guarantees, depending on the algorithm~\cite{boumal2018global,absil2007trust} and have been successfully applied to low-rank matrix completion~\cite{vandereycken2013low,keshavan2010matrix} and bounded-rank optimization via preconditioned optimization on the Grassmann manifold~\cite{boumal2015low}. On a smooth feasible manifold, first-order criticality yields M-, B-, and P-stationarity, but this correspondence does not by itself cover rank-deficient limits. From a broader geometric perspective, desingularization techniques address the bounded-rank set rather than the fixed-rank manifold. The desingularization of bounded-rank matrices, introduced in~\cite{khrulkov2018desingularization}, augments the bounded-rank variety as a smooth manifold
\[
\mathcal{M}_r = \{(X, G) \in \mathbb{R}^{n \times p} \times \mathrm{Gr}(p, p-r) \mid XG = 0\}
\]
by introducing a slack variable $G$ that encodes the rank deficiency of $X$. Optimization over bounded-rank matrices through desingularization~\cite{rebjock2024optimization} provides joint global and local guarantees, transforming the optimization over the nonsmooth bounded-rank set into optimization over a smooth manifold. Second-order criticality of this lifting yields B-stationarity of the matrix variable, which is also P-stationarity for the pure bounded-rank set~\cite{rebjock2024optimization}. Nevertheless, both classes of manifold-based methods face notable practical challenges. Traditional fixed-rank Riemannian approaches rely on specialized geometric computations that are intricate and computationally intensive for large-scale problems~\cite{boumal2023introduction,mishra2012fixed}. Moreover, when the rank of the solution is strictly lower than the search rank $r$, the manifold does not contain the true solution~\cite{levin2023finding}. Similarly, while theoretically elegant, desingularization techniques can be complex to implement, particularly within broader algorithmic frameworks~\cite{khrulkov2018desingularization,rebjock2024optimization}.

\textbf{Space-decoupling (SD) framework.} The SD framework~\cite{yang2026space} tackles problem~\eqref{eq:ccop} with equality constraints satisfying the \textit{orthogonal invariance} property. Among existing approaches, this framework is, to our knowledge, a direct method for a structured subclass of problem~\eqref{eq:ccop}. Its core idea is to desingularize the feasible set as a smooth manifold
\[
\mathcal{M}_h = \{(X, G) \in \mathbb{R}^{n \times p} \times \mathrm{Gr}(p, p-r) \mid XG = 0,\, h(X) = 0\},
\]
which incorporates additional equality constraints relative to the original desingularized manifold $\mathcal{M}_r$. This formulation decouples the rank constraint and orthogonally invariant equality constraints, enabling the direct application of Riemannian optimization algorithms on $\mathcal{M}_h$. Although the SD framework demonstrates effectiveness for problems satisfying orthogonal invariance, it exhibits substantial limitations. It is inapplicable to general equality constraints lacking orthogonal invariance, such as linear constraints $\langle A, X \rangle = b$ and affine constraints $BX = c$~\cite{recht2010guaranteed}, and may require additional geometric constructions for orthogonally invariant constraints with complex Riemannian geometry~\cite{yang2026space}. Additionally, its dependence on Grassmannian geometry and projector variables can increase computational and storage costs, depending on the representation. The SD framework transfers second-order stationarity of its smooth reformulation to B-stationarity of the original problem. In Theorem~\ref{thm:bp-normal-ccop}, we will prove that, under Assumption~\ref{as:f-c-X}, the regular and proximal normal cones to the feasible set of \eqref{eq:ccop} coincide. Consequently, for the orthogonally invariant problems covered by SD, second-order stationary accumulation points of the reformulation map to P-stationary points of \eqref{eq:ccop}. A guarantee covering rank-deficient limits therefore requires second-order stationarity in the existing SD analysis and needs a second-order Riemannian method.

Table~\ref{tab:method_comparison} summarizes the comparison of various methods for solving~\eqref{eq:ccop}, including our upcoming approach.
\begin{table}[htbp]
\centering
\resizebox{\linewidth}{!}{
\begin{tabular}{|l|cccc|}
\hline
& \textbf{Projection-Based} & \textbf{Factorization} & \textbf{SD Framework} & \textbf{Ours} \\
\hline
Orthogonal Invariance & Not required& Not required& \textbf{Required}& Not required\\
\hline
LICQ & Not required & Problem dependent & Required & Required\\
\hline
Feasibility preservation& Hard & Specialized & Manifold retractions & \textbf{Not needed} \\
\hline
\multirow{2}{*}{Convergence Guarantee} & P-stationarity if& \multirow{2}{*}{Factor-space stationarity} & B/P-stationarity via& \multirow{2}{*}{\textbf{P-stationarity}}\\
& projections computable& & second-order methods& \\
\hline
Complex Constraints & Projection dependent & Problem dependent & Geometry dependent & Mapping dependent \\
\hline
\end{tabular}}
\caption{Comparison of methods for solving \eqref{eq:ccop}.}
\label{tab:method_comparison}
\end{table}

In summary, existing methods such as projection, factorization, and Riemannian approaches handle the rank constraint effectively but struggle with equality coupling. The SD framework manages coupling, but it requires orthogonal invariance and problem-specific geometric operations. This motivates the development of a method that supports general equality constraints while maintaining computational efficiency.

\subsection{Motivation}

The constraint dissolving (CDF) approach~\cite{xiao2020class,xiao2024dissolving,xiao2025exact} offers a different perspective on this tension. Rather than lifting the problem to a higher-dimensional manifold, CDF transforms the coupled problem into a simple penalty form while preserving the original variable space, thereby avoiding the additional lifted variables and geometric computations required by manifold-based methods, enabling the direct use of standard optimization solvers for the transformed problem.

However, existing theoretical guarantees for the CDF framework apply only to problems with unconstrained domains~\cite{xiao2024dissolving} or convex constraint sets~\cite{xiao2025exact}. For problem~\eqref{eq:ccop}, where the bounded-rank set is nonconvex, extending the CDF framework requires additional theoretical work. The central question is whether constraint dissolving mappings that ensure equivalence can be efficiently constructed for the bounded-rank set, and whether the resulting penalized problem admits efficient solution algorithms.

\subsection{Contributions}

This paper extends the constraint dissolving approach to nonconvex non-regular bounded-rank sets in problem \eqref{eq:ccop}. Specifically, we transform \eqref{eq:ccop} into the following constraint dissolving problem:
\begin{equation}
\label{eq:ccdp}\tag{CCDP}
\begin{aligned}
\min_{X \in \Rnp} \quad &\phi(X) := f\ssp{\A(X)} + \frac{\beta}{2} \norm{h(X)}^2\\
\mathrm{s.t.} \quad &\rank{X} \leq r,
\end{aligned}
\end{equation}
where $\A$ denotes the constraint dissolving mapping.

We address the limitation of the constraint dissolving approach for solving problems constrained by convex sets, as referenced in \cite{xiao2025exact}, by extending its application to bounded-rank sets. Such a generalization is non-trivial and necessitates an additional condition on the constraint dissolving mapping that can be satisfied by constructions for bounded-rank sets. We analyze the relationship of stationary points under various notions of normal cones between the original problem \eqref{eq:ccop} and the transformed penalized problem \eqref{eq:ccdp}. Under mild assumptions, we demonstrate that the P-stationary and B-stationary of \eqref{eq:ccop} coincide. Moreover, \eqref{eq:ccop} and \eqref{eq:ccdp} possess identical P-stationary points.

For the penalized pure rank constraint problem \eqref{eq:ccdp}, this paper proposes a projected gradient descent method integrated with an acceleration technique. We present a rigorous convergence analysis establishing that the iterative sequences yield P-stationarity of all its accumulation points, while the guarantees of many existing approaches are stated in terms of M-stationarity, or B-stationarity but require second-order methods. Comprehensive numerical experiments verify the effectiveness of the proposed algorithm, illustrating its superior performance over existing methods across diverse practical applications.

\subsection{Organization}

The rest of this paper is organized as follows. Section \ref{sec:PRE} introduces some necessary preliminaries for this paper. Section \ref{sec:CDF} studies CDF over the bounded-rank set and establishes the equivalence between the original constrained problem and the penalized problem. Section \ref{sec:ALG} presents the projected gradient algorithm for solving \eqref{eq:ccdp} and analyzes its convergence properties. Section \ref{sec:NUM} reports numerical experiments comparing our approach with existing methods. Section \ref{sec:CON} concludes the paper with a discussion of contributions and future research directions.

\section{Preliminaries}
\label{sec:PRE}

\subsection{Notations}

Throughout this paper, we define $\C:=\{X\in\Rnp\mid h(X) = 0\}$. Consequently, the feasible set can be expressed as $\K:=\C\cap\X$. Let $M$ be a matrix or tensor. We use $\mathrm{range}(M)$ to denote the range subspace of the linear mapping $M[\cdot]$ and $P_M$ to denote the projection operator onto $\mathrm{range}(M)$. The minimum singular value of $M$ is denoted by $\sigma_{\min}(M)$. For any smooth mapping $\mathcal{T}$, the adjoint Jacobian of $\mathcal{T}$ at $X\in\Rnp$ is denoted by $\nabla\mathcal{T}(X)$. For a closed set $\mathcal{Y}\subset\Rnp$, $\mathcal{T}_\mathcal{Y}(X)$ denotes the tangent cone, while $\N_\mathcal{Y}(X)$, $\widehat{\N}_\mathcal{Y}(X)$, and $\widehat{\widehat{\N}}_\mathcal{Y}(X)$ denote the general normal cone, regular normal cone, and proximal normal cone at $X\in\mathcal{Y}$, respectively. The projection (set) of $X\in\Rnp$ onto a closed set $\mathcal{Y}$ is defined as $\Pi_\mathcal{Y}(X) := \arg\min\limits_{Y\in\mathcal{Y}}\nnp{Y - X}_F$, and $\mathrm{dist}\ssp{X, \mathcal{Y}} := \nnp{Z - X}_F$ for any $Z\in\Pi_\mathcal{Y}\ssp{X}$. The bounded-rank set $\llp{X\in\Rnp \mid \rank{X}\leq r}$ is abbreviated by $\Rnp_{\leq r}$. If $M$ is a square matrix, then the symmetrization of $M$ is denoted by $\mathrm{sym}\ssp{M}$.

\subsection{Stationarities}

We first introduce the geometric concepts that play a central role in the analysis of optimization problems over general closed sets.

\begin{defin}[Tangent Cone \cite{rockafellar1998variational} Definition 6.1]\label{def:tangent}
For a closed set $\mathcal{Y}\subset\Rn$ and a point $x\in\mathcal{Y}$, the tangent cone to $\mathcal{Y}$ at $x$ is defined as
\[
\mathcal{T}_{\mathcal{Y}}(x) := \llp{d \in \Rn \mid \exists\, \tau_\nu \downarrow 0,\, d_\nu \to d \text{ with } x + \tau_\nu d_\nu \in \mathcal{Y}}.
\]
\end{defin}

\begin{defin}[Normal Cones \cite{rockafellar1998variational}]\label{def:normal-cones}
For a closed set $\mathcal{Y}\subset\Rn$ and a point $x\in\mathcal{Y}$, the three types of normal cones are defined as follows.
\begin{enumerate}
\item The \textit{proximal normal cone} to $\mathcal{Y}$ at $x$ is
\[
\widehat{\widehat{\N}}_{\mathcal{Y}}(x) := \llp{d \in \Rn \mid \exists\, \tau > 0 \text{ such that } x \in \Pi_{\mathcal{Y}}\ssp{x + \tau d}}.
\]
\item The \textit{regular (Fr\'echet) normal cone} to $\mathcal{Y}$ at $x$ is
\[
\widehat{\N}_{\mathcal{Y}}(x) := \llp{d \in \Rn \mid \inner{d, y - x} \leq o\ssp{\nnp{y - x}} \text{ for } y \in \mathcal{Y}}.
\]
\item The \textit{general (Mordukhovich/limiting) normal cone} to $\mathcal{Y}$ at $x$ is
\[
\N_{\mathcal{Y}}(x) := \llp{d \in \Rn \mid \exists\, x_\nu \xrightarrow{\mathcal{Y}} x,\, d_\nu \to d \text{ with } d_\nu \in \widehat{\N}_{\mathcal{Y}}(x_\nu)}.
\]
\end{enumerate}
\end{defin}

\begin{rmk}[The equivalent definition of the proximal normal cone]
\label{rem:equivalent_definitions}
The projection-based definition used in the statement is equivalent to the following quadratic-upper-bound characterization:
\begin{equation}
\label{eq:quad_def}
\begin{aligned}
\widehat{\widehat{\mathrm{N}}}_{\mathcal{Y}}(x)
={}& \bigl\{ d \mid \exists\,\sigma \ge 0,\; \exists\,\varepsilon > 0
\text{ such that }\\
&\langle d, y - x\rangle \leq \sigma\nnp{y - x}^2
\quad \forall\,y \in \mathcal{Y} \cap \mathcal{B}(x, \varepsilon) \bigr\},
\end{aligned}
\end{equation}
where $\mathcal{B}(x,\varepsilon)$ denotes the open ball with center $x$ and radius $\varepsilon$. This equivalence is established in \cite[Proposition 6.45, Theorem 6.46]{rockafellar1998variational}. See also \cite{poliquin2000local}, where both formulations are used interchangeably in the development of prox-regularity theory.
\end{rmk}

Following \cite{olikier2024projected}, we clarify three types of stationary points on general closed sets for subsequent equivalence analysis.

\begin{defin}[Stationarity Concepts \cite{olikier2024projected} Definition 1.1]\label{def:stationary}
For any smooth function $\psi$ and closed set $\mathcal{Y}$, a point $y \in \mathcal{Y}$ is said to be:
\begin{itemize}
\item[(1)] Mordukhovich stationary (M-stationary): if $-\nabla \psi(y) \in \N_{\mathcal{Y}}(y)$;
\item[(2)] Bouligand stationary (B-stationary): if $-\nabla \psi(y) \in \widehat{\N}_{\mathcal{Y}}(y)$;
\item[(3)] Proximally stationary (P-stationary): if $-\nabla \psi(y) \in \widehat{\widehat{\N}}_{\mathcal{Y}}(y)$.
\end{itemize}
\end{defin}

These normal cones satisfy the nested relationship
\[
\widehat{\widehat{\N}}_{\mathcal{Y}}(x) \subset \widehat{\N}_{\mathcal{Y}}(x) \subset \N_{\mathcal{Y}}(x), \quad \forall x \in \mathcal{Y}.
\]
The set $\Rnp_{\leq r}$ is not Clarke regular at points where the rank is strictly less than $r$, meaning the second inclusion is strict at such points \cite[Proposition 7.1]{olikier2024projected}. This distinction between stationary concepts is crucial for convergence analysis of optimization algorithms.

The following definition gives the specific stationarity conditions for \eqref{eq:ccop} under three types of normal cones.

\begin{defin}[Stationarity for CCOP]\label{def:ccop-stationarity}
A feasible point $X\in\C\cap\X$ is called \begin{itemize}
\item[(1)] an M-stationary point of \eqref{eq:ccop}, if $0 \in \nabla f(X)+\N_{\K}(X)$;
\item[(2)] a B-stationary point of \eqref{eq:ccop}, if $0 \in \nabla f(X)+\widehat{\N}_{\K}(X)$;
\item[(3)] a P-stationary point of \eqref{eq:ccop}, if $0 \in \nabla f(X)+\widehat{\widehat{\N}}_{\K}(X)$.
\end{itemize} 

\end{defin}

For any $X \in \Rnp$ with $\rank{X} = s$, the compact singular value decomposition (SVD) of $X$ is given by
\[
X = \mmp{U(X)\; U_\bot(X)}\bmt{\Sigma(X) & 0 \\ 0 & 0}\mmp{V(X)\; V_\bot(X)}\tp,
\]
where $U(X) \in \bb{R}^{n \times s}$, $U_\bot(X) \in \bb{R}^{n \times (n-s)}$, $V(X) \in \bb{R}^{p \times s}$, $V_\bot(X) \in \bb{R}^{p \times (p-s)}$, and $\Sigma(X)\in\bb{R}^{s\times s}$ is diagonal. We define the adjoint and directional derivative of $h$ as
\begin{equation}\label{eq:nabla-compute}
(\nabla h)^*(X)[D] := \lim_{t\to 0} \frac{h(X+tD) - h(X)}{t}, \quad 
\nabla h(X)[\lambda] := \frac{\partial }{\partial X} \inner{h(X), \lambda}.
\end{equation}

There are several existing works analyzing the geometry properties of the bounded-rank set $\Rnp_{\leq r}$. In the following, we briefly introduce the characterization of the normal cones of $\Rnp_{\leq r}$.

\begin{prop}[Regular and limiting normal cones of $\Rnp_{\leq r}$ (\cite{vandereycken2013low, schneider2015convergence})]\label{thm:nc-lr}
The regular normal cone of $\Rnp_{\leq r}$ at $X\in\Rnp_{\leq r}$ with $s:=\rank{X}$ is given by
\[
\widehat{\N}_{\Rnp_{\leq r}}\ssp{X} =
\left\{
\bal
&U_\bot(X)\bb{R}^{(n-r)\times (p-r)}V_\bot(X)\tp &\rank{X} = r,\\
&0 &\rank{X} < r.
\eal
\right.
\]
The limiting normal cone of $\Rnp_{\leq r}$ at $X\in\Rnp_{\leq r}$ is given by
\[
\N_{\Rnp_{\leq r}}\ssp{X} = U_\bot(X)\bb{R}^{(n-s)\times (p-s)}_{\leq \min(n,p)-r}V_\bot(X)\tp. 
\]
\end{prop}

Moreover, $\widehat{\widehat{\N}}_{\Rnp_{\leq r}}(X)=\widehat{\N}_{\Rnp_{\leq r}}(X)$ holds for any $X\in\Rnp_{\leq r}$. Indeed, both cones equal $\{0\}$ when $\rank{X}<r$. When $\rank{X}=r$, for any $W\in\bb{R}^{(n-r)\times(p-r)}$, the Eckart--Young theorem \cite{eckart1936approximation} yields \(X\in\Pi_{\Rnp_{\leq r}}\ssp{X+\tau U_\bot(X)WV_\bot(X)\tp}\) for any sufficiently small $\tau>0$, since the nonzero singular values of $\tau W$ are then smaller than those of $X$.

\section{The Constraint Dissolving Function}\label{sec:CDF}

This section establishes the theoretical foundation for constraint dissolving functions (CDF) over bounded-rank sets. We first formulate the constraint dissolving mapping and show that we can construct this mapping at low computational cost for many coupled equality constraint mappings. We then introduce several assumptions on the objective and the constraint mapping, and confirm that many application problems meet these assumptions. Under these assumptions, we first establish the normal cone structure of the feasible set $\K$ of \eqref{eq:ccop}, demonstrating that its proximal and regular normal cones coincide and admit the explicit decomposition \eqref{eq:bp-normal-ccop}. This structural result implies that B-stationarity and P-stationarity coincide for \eqref{eq:ccop}, so that a single notion of stationarity suffices for the coupled problem. Building on this structural result together with a family of residual estimates, we finally prove that \eqref{eq:ccop} and \eqref{eq:ccdp} share exactly the same P-stationary points.

\subsection{Construction of Constraint Dissolving Mapping}

In this paper, the constraint dissolving mapping for \eqref{eq:ccop} is defined by
\begin{equation}
\label{eq:A-define-1}
\mathcal{A}(X) := \ssp{I_n - \mathcal{Q}(X)[h(X)]}X,
\end{equation}
where the linear mapping \(\mathcal{Q}(X) : \mathbb{R}^{m}\to\bb{R}^{n\times n}\) satisfies
\begin{equation}
\label{eq:A-define-2}
(\nabla h)^*(X)[\mathcal{Q}(X)[\lambda]X] = \lambda
\end{equation}
for any $X\in\C$ and $\lambda\in\Rm$.

The framework proposed in \cite{xiao2025exact} establishes the existence of the constraint dissolving mapping of \eqref{eq:A-define-1} type with a specifically designed projective mapping for $\X$, but typically requires matrix inversion operations. Construction \eqref{eq:A-define-1} yields a broader form of constraint dissolving mappings for \eqref{eq:ccop}, so that closed-form ones without computing matrix inverses can be obtained in many cases. We first provide several representative examples and then verify that these two constructions satisfy several propositions.

\paragraph{Spherical Data Fitting}
For $h(X)=\diag{XX\tp}-\mathbf{1}_n$, we can compute that $(\nabla h)^*(X)[\mathcal{Q}(X)[\lambda]X]=2\diag{\mathcal{Q}(X)[\lambda]XX\tp}$. Let $\mathcal{Q}(X)[\lambda] := \frac{1}{2}\mathrm{Diag}\ssp{\lambda}$. Then
\[
\A(X)=X-\mathcal{Q}(X)[h(X)]X=\ssp{\frac{3}{2}I_n-\frac{1}{2}\mathrm{Diag}\ssp{XX\tp}}X.
\]

\paragraph{Graph Similarity Measuring}
For $h(X)=\nnp{X}_F^2-1$, we can compute that $(\nabla h)^*(X)[\mathcal{Q}(X)[\lambda]X]=2\tr\ssp{X\tp\mathcal{Q}(X)[\lambda]X}$. Let $\mathcal{Q}(X)[\lambda] := \frac{1}{2}\lambda I_n$. Then $\A(X)=\ssp{I_n-\mathcal{Q}(X)[h(X)]}X=\ssp{\frac{3}{2}-\frac{1}{2}\nnp{X}_F^2}X$.

\paragraph{International Migration Stock Estimation}
For $h(X)=X\mathbf{1}_p - b$, we have $(\nabla h)^*(X)[\mathcal{Q}(X)[\lambda]X]=\mathcal{Q}(X)[\lambda]X\mathbf{1}_p$. Let $\mathcal{Q}(X)[\lambda] := \frac{1}{\nnp{b}^2}\lambda b\tp$. Then 
\[
\A(X)=\ssp{I_n-\mathcal{Q}(X)[h(X)]}X=\ssp{I_n-\frac{1}{\nnp{b}^2}\ssp{X\mathbf{1}_p - b}b\tp}X.
\]

\paragraph{Image Denoising}
For $h(X)=\mathrm{vec}_M\ssp{M\odot (X -B)}$ where $\mathrm{vec}_M(Z)$ is the vectorization of the elements of $Z$ on mask $M$, we have $(\nabla h)^*(X)[\mathcal{Q}(X)[\lambda]X]=\mathrm{vec}_M\ssp{M\odot\ssp{\mathcal{Q}(X)[\lambda]X}}$. For the numerical implementation, we use the regularized mapping $\mathcal{Q}(X)[\lambda] := \mathrm{unvec}_M\ssp{\lambda}\ssp{X\tp X + \sigma\nnp{h(X)}I_p}^{-1}X\tp$, where $\sigma>0$ and $\mathrm{unvec}_M$ puts the elements of $\lambda$ onto the nonzero positions of mask $M$. This regularization is well-defined and
\[\bal
\A(X)=&\ssp{I_n-\mathcal{Q}(X)[h(X)]}X \\
={}& X - \ssp{M\odot (X - B)}\ssp{X\tp X + \sigma\nnp{h(X)}I_p}^{-1}X\tp X.
\eal\]

\subsection{Assumptions}

We now introduce a mild assumption regarding $f$, $h$, and $\mathcal{X}$.

\begin{assumpt}\label{as:f-c-X}
\begin{itemize}
\item[(1)] The objective function $f$ is continuously differentiable with locally Lipschitz continuous gradient on an open neighborhood $\Omega$ of $\X$.
\item[(2)] The constraint mapping $h: \Rnp \to \Rm$ is continuously differentiable with locally Lipschitz continuous Jacobian on $\Omega$.
\item[(3)] There exists a compact set $\mathcal{U}\subset\Rnp$ such that
\begin{equation}\label{eq:as-3-1}
\|\nabla h(X)[\lambda]\|_F > 0,
\end{equation}
for any $X\in\mathcal{U}$ and $\lambda\in\Rm$, $\lambda\neq 0$, and equation
\begin{equation}\label{eq:as-3-2}
\nabla h\ssp{X}\mmp{\lambda} = U_\bot(X) WV_\bot(X)\tp
\end{equation}
has no nonzero solution $\lambda\in\Rm$ and $W\in\bb{R}^{(n-s)\times (p-s)}$ for any $X\in\K\cap\mathcal{U}$ with $\rank{X}=s$.
\end{itemize}
\end{assumpt}

\begin{rmk}\label{rmk:cq}
The first condition \eqref{eq:as-3-1} in Assumption \ref{as:f-c-X} (3) means that $\nabla h(X)$ is of full rank on $\mathcal{U}$. The second condition \eqref{eq:as-3-2} is equivalent to the general normal cone transversality condition $\N_{\Rnp_s}(X)\cap\mathrm{range}\ssp{\nabla h(X)}=\llp{0}$. Moreover, for any $X\in\K\cap\mathcal{U}$ with $\rank{X}=s$, when $\nabla h(X)$ is of full rank, then $\N_{\Rnp_s}(X)\cap\mathrm{range}\ssp{\nabla h(X)}=\llp{0}$ is equivalent to $(\nabla h)^*(X)\mmp{\mathcal{T}_{\Rnp_s}(X)}=\Rm$.
\end{rmk}

In the rest of this paper, Assumption \ref{as:f-c-X} (3) is called the \textit{rank-$s$ constraint qualification} on $\mathcal{U}$. The following assumption is necessary for global equivalence analysis.

\begin{assumpt}[\cite{xiao2025exact} Assumption 3.26 (2)]\label{as:global}
There exists a constant $\nu>0$ such that for any $X\in\X\cap\mathcal{U}$ with $\rank{X}=r$, it holds that \[\begin{aligned}
&\dist{\nabla h(X)[h(X)], U_\bot(X)\bb{R}^{(n-r)\times (p-r)}V_\bot(X)\tp} \\
&\geq \nu\nnp{h(X)}.
\end{aligned}\]
\end{assumpt}

Finding solutions for non-convex constrained optimization problems is inherently challenging. To address this difficulty, constraint qualification or non-degeneracy conditions are typically imposed. As noted in \cite[Remark 3.27]{xiao2025exact}, Assumption \ref{as:global} represents a common non-degeneracy condition for infeasible methods such as augmented Lagrangian and sequential quadratic programming. It ensures sequential convergence to the feasible region. Moreover, the strong LICQ condition implies Assumption \ref{as:global}, rendering it acceptable in practice.

We now demonstrate through several examples that these two assumptions are not restrictive to satisfy in problems under the \eqref{eq:ccop} formulation. In verifying \eqref{eq:as-3-1} and \eqref{eq:as-3-2}, we take $X\in\K$ with $\rank{X}=s$ and $W\in\bb{R}^{(n-s)\times(p-s)}$.

\paragraph{Frobenius Sphere}
When $\C$ is the unit Frobenius sphere, i.e., $h(X):=\nnp{X}_F^2 - 1$, we have
\[\bal
\nabla h(X)[\lambda] &= \frac{\partial}{\partial X}\inner{h\ssp{X}, \lambda} = 2\lambda X,\\
\ssp{\nabla h}^*(X)[D] &= \lim_{t\to 0}\frac{\tr\ssp{(X+tD)\tp(X+tD)} - \tr\ssp{X\tp X}}{t} = 2\tr\ssp{X\tp D}.
\eal\]
Thus, $\nnp{\nabla h(X)[\lambda]}_F = 2\nnp{X}_F|\lambda| = 2|\lambda| > 0$ for $\lambda \neq 0$. Moreover,
\[
(\nabla h)^*\ssp{X}\mmp{U_\bot(X) WV_\bot(X)\tp} = 2\tr\ssp{X\tp U_\bot(X) WV_\bot(X)\tp} = 0,
\]
which obviously satisfies \eqref{eq:as-3-2}.

To verify Assumption~\ref{as:global}, fix $\delta\in(0,1)$ and choose the compact set $\mathcal{U}=\{X\in\Rnp:|h(X)|\leq\delta\}$. For every $X\in\X\cap\mathcal{U}$ with $\rank{X}=r$, we have $\|X\|_F^2\geq1-\delta$. Since $X$ is orthogonal to $\N_{\X}(X)$ in the Frobenius inner product, it follows that
\[
\begin{aligned}
&\dist{\nabla h(X)[h(X)],\N_{\X}(X)}=\|2h(X)X\|_F\\
=&2\|X\|_F|h(X)|\geq 2\sqrt{1-\delta}\,|h(X)|.
\end{aligned}
\]
Thus, Assumption~\ref{as:global} holds with $\nu=2\sqrt{1-\delta}>0$.

\paragraph{Oblique Manifold}
When $\C$ is an oblique manifold, i.e., $h(X)=\mathrm{diag}\ssp{XX\tp} - \mathbf{1}_n$, we have
\[\bal
\nabla h(X)[\lambda] &= \frac{\partial}{\partial X}\inner{h(X), \lambda} = 2\mathrm{Diag}\ssp{\lambda}X,\\
\ssp{\nabla h}^*(X)[D] &= \lim_{t\to 0}\frac{\mathrm{diag}\ssp{(X+tD)(X+tD)\tp} - \mathrm{diag}\ssp{XX\tp}}{t} \\
&= 2\mathrm{diag}\ssp{DX\tp}.
\eal\]
Thus, $\nnp{(\nabla h)^*(X)[\nabla h(X)[\lambda]]} = \nnp{4\mathrm{Diag}\ssp{\mathrm{diag}\ssp{XX\tp}}\lambda} = 4\nnp{\lambda} > 0$ for $\lambda \neq 0$. Furthermore,
\[
(\nabla h)^*\ssp{X}\mmp{U_\bot(X) WV_\bot(X)\tp} = 2\mathrm{diag}\ssp{U_\bot(X) WV_\bot(X)\tp X\tp} = 0,
\]
which satisfies \eqref{eq:as-3-2}.

To verify Assumption~\ref{as:global}, fix $\delta\in(0,1)$ and choose the compact set $\mathcal{U}=\{X\in\Rnp:\|h(X)\|_\infty\leq\delta\}$. Writing $x_i^\top$ for the $i$th row of $X$, we have $1-\delta\leq\|x_i\|^2=1+h_i(X)\leq1+\delta,i=1,\ldots,n,X\in\mathcal{U}$. For every $X\in\X\cap\mathcal{U}$ with $\rank{X}=r$ and every $Z\in\N_{\X}(X)$, the identity $ZX^\top=0$ gives $\langle\nabla h(X)[h(X)],Z\rangle=2\operatorname{tr}\bigl(\mathrm{Diag}(h(X))XZ^\top\bigr)=0$. Consequently, \[\begin{aligned}
\dist{\nabla h(X)[h(X)],\N_{\X}(X)}={}&2\|\mathrm{Diag}(h(X))X\|_F\\
={}&2\left(\sum_{i=1}^n h_i(X)^2\|x_i\|^2\right)^{1/2}\\
\geq{}&2\sqrt{1-\delta}\,\|h(X)\|.
\end{aligned}\] Hence, Assumption~\ref{as:global} holds with $\nu=2\sqrt{1-\delta}>0$.

\begin{rmk}
For any orthogonally invariant $\C$ with $h(X)=\hat h(XX\tp)$ for a continuously differentiable $\hat h$, \eqref{eq:as-3-2} holds whenever \eqref{eq:as-3-1} holds. This follows from
\[\begin{gathered}
\ssp{\nabla h}^*(X)[D] = \ssp{\nabla \hat{h}}^*\ssp{XX\tp}\mmp{DX\tp + XD\tp},\\
\ssp{\nabla h}^*\ssp{X}\mmp{U_\bot(X) WV_\bot(X)\tp} \\
= \ssp{\nabla \hat{h}}^*\ssp{XX\tp}\mmp{\mathrm{sym}\ssp{U_\bot(X) WV_\bot(X)\tp X\tp}} = 0.
\end{gathered}\]
\end{rmk}

\paragraph{Linear Constraints}
For a general linear constraint $h(X)=\diag{C_L\tp XC_R} - b$, where $C_L$ and $C_R$ are full-rank tall matrices and $b > 0$, we have
\[
\nabla h(X)[\lambda] = \frac{\partial}{\partial X}\ssp{\tr\ssp{\diag{\lambda}\tp C_L\tp XC_R}-\lambda\tp b} = C_L\diag{\lambda}C_R\tp.
\]
Thus, $\nabla h(X)[\lambda] = 0$ implies that $\lambda = 0$, which indicates that equation \eqref{eq:as-3-1} is satisfied. To verify \eqref{eq:as-3-2}, suppose that $C_L\diag{\lambda}C_R\tp = U_\bot\ssp{X}WV_\bot\ssp{X}\tp$. Then $C_L\diag{\lambda}C_R\tp X\tp=0$, and the full column rank of $C_L$ yields $\diag{\lambda}C_R\tp X\tp=0$, i.e., $\lambda_i Xc_{R,i}=0$ for $i=1,\ldots,m$, where $c_{L,i}$ and $c_{R,i}$ denote the $i$-th columns of $C_L$ and $C_R$, respectively. Since $c_{L,i}\tp Xc_{R,i}=b_i>0$ implies $Xc_{R,i}\neq 0$, we have $\lambda=0$ and hence $W=0$. Therefore, \eqref{eq:as-3-2} holds.

To verify Assumption~\ref{as:global}, choose $R>0$ and set $\mathcal{U}:=\Big\{X\in\Rnp\mid\|X\|_F\leq R,|h_i(X)|\leq\frac{b_i}{2},i=1,\ldots,m\Big\}$. This set is compact. Given any compact subset of $\K$, choosing $R$ strictly larger than the maximum Frobenius norm on that subset makes $\mathcal{U}$ a neighborhood of that subset. Let $\sigma_L>0$ be the smallest singular value of $C_L$. For every $X\in\X\cap\mathcal{U}$ with $\rank{X}=r$,
\[
\|Xc_{R,i}\|
\geq\frac{|c_{L,i}^\top Xc_{R,i}|}{\|c_{L,i}\|}
=\frac{|b_i+h_i(X)|}{\|c_{L,i}\|}
\geq\frac{b_i}{2\|c_{L,i}\|},\;\; i=1,\ldots,m.
\]
For any $Z\in\N_{\X}(X)$, we have $ZX^\top=0$, and therefore
\[
\begin{aligned}
&R\|\nabla h(X)[h(X)]-Z\|_F
\geq\|(\nabla h(X)[h(X)]-Z)X^\top\|_F\\
={}&\|C_L\mathrm{Diag}(h(X))(XC_R)^\top\|_F\\
\geq &\sigma_L
\left(\sum_{i=1}^m h_i(X)^2\|Xc_{R,i}\|^2\right)^{1/2}\\
\geq{}&\frac{\sigma_L}{2}\left(\min_{1\leq i\leq m}\frac{b_i}{\|c_{L,i}\|}\right)\|h(X)\|.
\end{aligned}
\]
Taking the infimum over $Z\in\N_{\X}(X)$ yields
\[
\dist{\nabla h(X)[h(X)],\N_{\X}(X)}
\geq\nu\|h(X)\|,\;\;\nu:=\frac{\sigma_L}{2R}
\min_{1\leq i\leq m}\frac{b_i}{\|c_{L,i}\|}>0.
\]
This proves Assumption~\ref{as:global} for all $X\in\X\cap\mathcal{U}$ with $\rank{X}=r$.

\subsection{Geometry of the Coupled Feasible Set}

We begin the analysis with the geometric structure of the feasible set $\K$ of \eqref{eq:ccop}. In the rest of this section, let $\mathcal{V}$ be a compact neighborhood of $\K\cap\mathcal{U}$ such that $\nabla h(X)$ remains full rank on $\mathcal{V}$, and whenever $X\in\X$ and $\dist{X,\C\cap\mathcal{U}}$ is sufficiently small, every projection point $Z\in\Pi_\C(X)$, the image $\A(X)$ and segments $\mmp{X,Z}$ and $\mmp{X,\A(X)}$ belong to $\mathcal{V}$. The existence of $\mathcal{V}$ follows directly from the compactness of $\mathcal{U}$. Table \ref{tab:const} summarizes the constants used in the theoretical analysis, all of which are taken over $\mathcal{V}$.

\begin{table}[htbp]
\centering
\resizebox{\linewidth}{!}{
\begin{tabular}{|l|l|l|}\hline
\textbf{Constant} & \textbf{Definition} & \textbf{Description} \\\hline
$\sigma_{h'}$ & $\inf\limits_{X\in\mathcal{V}}\sigma_{\min}\ssp{\nabla h(X)}$ & Lower bound of the smallest singular value of $\nabla h(X)$ over $\mathcal{V}$ \\
$L_{h'}$ & $\sup\limits_{X,Y\in\mathcal{V},\,X\neq Y}\frac{\|\nabla h(X)-\nabla h(Y)\|_{\mathrm{op}}}{\|X-Y\|_F}$ & Lipschitz constant for $\nabla h(X)$ over $\mathcal{V}$ \\
$L_A$ & $\sup\limits_{X,Y\in\mathcal{V},\,X\neq Y}\frac{\|\A(X)-\A(Y)\|_F}{\|X-Y\|_F}$ & Lipschitz constant for $\A(X)$ over $\mathcal{V}$ \\
$L_{A'}$ & $\sup\limits_{X,Y\in\mathcal{V},\,X\neq Y}\frac{\|\nabla\A(X)-\nabla\A(Y)\|_{\mathrm{op}}}{\|X-Y\|_F}$ & Lipschitz constant for $\nabla\A(X)$ over $\mathcal{V}$ \\
$L_{(hA)'}$ & $\sup\limits_{X,Y\in\mathcal{V},\,X\neq Y}\frac{\|\nabla(h\circ\A)(X)-\nabla(h\circ\A)(Y)\|_{\mathrm{op}}}{\|X-Y\|_F}$ & Lipschitz constant for $\nabla(h\circ\A)(X)$ over $\mathcal{V}$ \\
$L_{f'}$ & $\sup\limits_{X,Y\in\mathcal{V},\,X\neq Y}\frac{\|\nabla f(X)-\nabla f(Y)\|_F}{\|X-Y\|_F}$ & Lipschitz constant for $\nabla f$ over $\mathcal{V}$ \\
$M_{f'}$ & $\sup\limits_{X\in\mathcal{V}}\|\nabla f(X)\|_F$ & Uniform bound for $\nabla f$ over $\mathcal{V}$ \\
$M_{h'}$ & $\sup\limits_{X\in\mathcal{V}}\|\nabla h(X)\|_{\mathrm{op}}$ & Uniform bound for $\nabla h$ over $\mathcal{V}$ \\
$M_{A'}$ & $\sup\limits_{X\in\mathcal{V}}\|\nabla\A(X)\|_{\mathrm{op}}$ & Uniform bound for $\nabla\A$ over $\mathcal{V}$ \\\hline
\end{tabular}
}
\caption{Definitions and descriptions of constants used in the analysis. The operator norm $\|\cdot\|_{\mathrm{op}}$ and the singular values are defined using the Frobenius inner product on matrix spaces and the Euclidean inner product on vector spaces.}
\label{tab:const}
\end{table}

\begin{lem}\label{lem:c-bound}
Suppose Assumption \ref{as:f-c-X} holds. For any $X\in\X$ such that $\mathrm{dist}(X,\C\cap\mathcal{U})$ is sufficiently small, it holds that $\nnp{h(X)}\geq\frac{1}{2}\sigma_{h'}\cdot\mathrm{dist}(X, \C)$.
\end{lem}

\begin{proof}
Let $Z\in\Pi_{\C}\ssp{X}$. It follows from the definition of $\mathcal{V}$ that $\mmp{X,Z}\subset\mathcal{V}$. Since $\nabla h(Z)$ is of full rank, the optimality condition of the projection yields $X-Z\in\widehat{\N}_\C(Z)=\mathrm{range}\ssp{\nabla h(Z)}$, and hence $\nnp{(\nabla h)^*(Z)[X-Z]}\geq\sigma_{h'}\nnp{X-Z}$. Together with $h(Z)=0$, we have
\[
\begin{aligned}
\nnp{h\ssp{X}} ={}& \nnp{h\ssp{X} - h\ssp{Z}} \\
\geq{}& \nnp{(\nabla h)^*(Z)[X-Z]} - L_{h'}\nnp{X-Z}^2 \\
\geq{}& \sigma_{h'}\dist{X,\C} - L_{h'}\dist{X,\C}^2,
\end{aligned}
\]
where the first inequality follows from the Lipschitz continuity of $\nabla h$ over $\mathcal{V}$. Then $\nnp{h\ssp{X}}\geq\frac{1}{2}\sigma_{h'}\dist{X, \C}$ holds whenever $\dist{X,\C}\leq\frac{\sigma_{h'}}{2L_{h'}}$. This completes the proof.
\end{proof}

We now turn to the normal cone structure of $\K$. Two elementary inclusions, valid at every point of $\K\cap\mathcal{U}$, are established first.

\begin{lem}
\label{lem:range_subset_proximal}
Assume Assumption \ref{as:f-c-X} holds. Let $\mathcal{C}\subset\K$ be an arbitrary closed subset and $X \in \mathcal{C}$, then $\mathrm{range}\ssp{\nabla h(X)} \subset\widehat{\widehat{\N}}_{\mathcal{C}}(X)$.
\end{lem}

\begin{proof}
Take any $\lambda\in\Rm$. For any $Y\in\mathcal{C}$, it holds that $h(Y)=h(X)=0$. Then it follows from Assumption \ref{as:f-c-X} (2) that
\[\bal
\inner{\nabla h(X)[\lambda], Y-X} ={}& \inner{\lambda, (\nabla h)^*(X)[Y-X]}\\
={}& \inner{\lambda, (\nabla h)^*(X)[Y-X] - h(Y) + h(X)} \\
={}& \mathcal{O}\ssp{\nnp{Y-X}_F^2}
\eal\]
as $Y\to X$ with $Y\in\mathcal{C}$. Together with \eqref{eq:quad_def}, we can conclude that $\nabla h(X)[\lambda]\in\widehat{\widehat{\N}}_{\mathcal{C}}(X)$. This completes the proof.
\end{proof}

\begin{lem}[Rank-$r$ regularity of the coupled feasible set]\label{lem:rank-r-regularity}
Suppose the rank-$s$ constraint qualification holds, then $\K=\C\cap\Rnp_{\leq r}$ is locally a smooth embedded manifold around $X\in\K\cap\mathcal{U}$ with $\rank{X}=r$, and
\[
\widehat{\widehat{\N}}_{\K}(X)=\widehat{\N}_{\K}(X)=\N_{\K}(X)
=\mathrm{range}\ssp{\nabla h(X)}+U_\bot(X)\bb{R}^{(n-r)\times(p-r)}V_\bot(X)^\top.
\]
\end{lem}

\begin{proof}
Let $\Rnp_r:=\{Y\in\Rnp\mid \rank{Y}=r\}$. Since $\rank{X}=r$, $\Rnp_{\leq r}$ coincides with the smooth manifold $\Rnp_r$ around $X$, whose normal space at $X$ is $U_\bot(X)\bb{R}^{(n-r)\times(p-r)}V_\bot(X)^\top$. Moreover, \eqref{eq:as-3-1} implies that $\C$ is a smooth manifold around $X$ with normal space $\mathrm{range}\ssp{\nabla h(X)}$, and \eqref{eq:as-3-2} implies that these two normal spaces intersect only at $0$. Hence $\C$ and $\Rnp_r$ intersect transversally at $X$, and thus $\K$ is locally a smooth embedded manifold around $X$. Furthermore, this transversality, together with \cite[Theorem 6.42]{rockafellar1998variational} and Proposition \ref{thm:nc-lr}, yields
\[
\N_{\K}(X)\subset\mathrm{range}\ssp{\nabla h(X)}+U_\bot(X)\bb{R}^{(n-r)\times(p-r)}V_\bot(X)^\top.
\]
On the other hand, Lemma \ref{lem:range_subset_proximal} gives $\mathrm{range}\ssp{\nabla h(X)}\subset\widehat{\widehat{\N}}_{\K}(X)$, and $\K\subset\Rnp_{\leq r}$ yields
\[
U_\bot(X)\bb{R}^{(n-r)\times(p-r)}V_\bot(X)^\top=\widehat{\widehat{\N}}_{\Rnp_{\leq r}}(X)\subset\widehat{\widehat{\N}}_{\K}(X).
\]
Since $\widehat{\widehat{\N}}_{\K}(X)$ is closed under addition by \eqref{eq:quad_def}, the above inclusion together with $\widehat{\widehat{\N}}_{\K}(X)\subset\widehat{\N}_{\K}(X)\subset\N_{\K}(X)$ completes the proof.
\end{proof}

\begin{lem}\label{lem:N-in-range-h}
Suppose Assumption \ref{as:f-c-X} holds. Let $X\in\mathcal K\cap\mathcal U$ satisfy $\operatorname{rank}(X)<r$, then $\widehat{\N}_{\mathcal K}(X)\subset\operatorname{range}(\nabla h(X))$.
\end{lem}

\begin{proof}
Set $s:=\rank{X}<r$. We first establish a local error bound of $\K$ around $X$. It follows from Proposition \ref{thm:nc-lr} that $DX\tp=0$ and $X\tp D=0$ for any $D\in\N_{\X}(X)$, and hence $\N_{\X}(X)\subset\N_{\Rnp_s}(X)$. Together with \eqref{eq:as-3-2} and $\N_{\C}(X)=\mathrm{range}\ssp{\nabla h(X)}$, we have $\N_{\C}(X)\cap\N_{\X}(X)=\{0\}$. Then \cite[Corollary~1 and Proposition~1]{kruger2017subtransversality} and Lemma \ref{lem:c-bound} yield a constant $\kappa>0$ such that
\begin{equation}\label{eq:local-eb}
\dist{Y,\K}\leq\kappa\dist{Y,\C}\leq\frac{2\kappa}{\sigma_{h'}}\nnp{h(Y)}
\end{equation}
holds for any $Y\in\X$ sufficiently close to $X$.

Now take any $Z\in\ker (\nabla h)^*(X)$ with a rank-one decomposition $Z=\sum_{i=1}^{\ell}u_iv_i^\top$. By the equivalent formulation of \eqref{eq:as-3-2} in Remark \ref{rmk:cq}, for each $i$ there exists $W_i\in\mathcal{T}_{\Rnp_s}(X)$ such that $(\nabla h)^*(X)[W_i]=(\nabla h)^*(X)[u_iv_i^\top]$. Let $W:=\sum_{i=1}^{\ell}W_i$, then $(\nabla h)^*(X)[W]=(\nabla h)^*(X)[Z]=0$. Since $\Rnp_s$ and $\C$ intersect transversally at $X$, it holds that
\[
W\in\mathcal{T}_{\Rnp_s}(X)\cap\ker (\nabla h)^*(X)
=\mathcal{T}_{\Rnp_s\cap\C}(X)
\subset\mathcal{T}_{\K}(X).
\]
Moreover, for each $i$, choose a smooth curve $P_i(t)$ in $\Rnp_s$ with $P_i(0)=X$ and $P_i'(0)=-W_i$, and let $Y_i(t):=P_i(t)+tu_iv_i^\top=X+t(u_iv_i^\top-W_i)+O(t^2)$. Then $\rank{Y_i(t)}\leq s+1\leq r$ and $h(Y_i(t))=t(\nabla h)^*(X)[u_iv_i^\top-W_i]+O(t^2)=O(t^2)$. Hence \eqref{eq:local-eb} implies $\dist{Y_i(t),\K}=O(t^2)$, which further illustrates that $u_iv_i^\top-W_i\in\mathcal{T}_{\K}(X)$. Here the rank-one decomposition of $Z$ is essential, as it guarantees that $Y_i(t)$ remains in $\X$.

Finally, for any $D\in\widehat{\N}_{\K}(X)=\mathcal{T}_{\K}(X)^\circ$, the decomposition $Z=W+\sum_{i=1}^{\ell}(u_iv_i^\top-W_i)$ implies $\inner{D,Z}\leq0$. Applying the same argument to $-Z$ yields $\inner{D,Z}=0$. Therefore, $D\in(\ker (\nabla h)^*(X))^\perp = \mathrm{range}\ssp{\nabla h(X)}$. This completes the proof.
\end{proof}

Combining the two inclusions above with the rank-$r$ regularity yields the main structural result.

\begin{theo}[Normal Cone Structure of the Coupled Feasible Set]
\label{thm:bp-normal-ccop}
Suppose Assumption~\ref{as:f-c-X} holds. Then, for every $X\in\K\cap\mathcal U$,
\begin{equation}\label{eq:bp-normal-ccop}
\widehat{\widehat{\N}}_{\K}(X) = \widehat{\N}_{\K}(X) = \mathrm{range}(\nabla h(X)) + \widehat{\N}_{\X}(X).
\end{equation}
Consequently, B-stationarity and P-stationarity are equivalent for \eqref{eq:ccop} at every point of $\K\cap\mathcal U$.
\end{theo}

\begin{proof}
Fix $X\in\K\cap\mathcal U$ and set $s:=\rank{X}$. If $s=r$, \eqref{eq:bp-normal-ccop} follows from
Lemma \ref{lem:rank-r-regularity}. If $s<r$, Lemma \ref{lem:range_subset_proximal} applied to $\mathcal{C}=\K$, together with Lemma \ref{lem:N-in-range-h}, yields
\[
\mathrm{range}(\nabla h(X)) \subset \widehat{\widehat{\N}}_{\K}(X) \subset \widehat{\N}_{\K}(X) \subset \mathrm{range}(\nabla h(X)).
\]
Hence all three sets coincide. Since $\widehat{\N}_{\X}(X)=\{0\}$ when $s<r$, \eqref{eq:bp-normal-ccop} follows. The equivalence of B-stationarity and P-stationarity is immediate from Definition~\ref{def:ccop-stationarity}.
\end{proof}

Theorem \ref{thm:bp-normal-ccop} thus provides a single explicit formula for the normal cone of $\K$ and settles the B-stationarity/P-stationarity distinction for \eqref{eq:ccop}.

\subsection{Equivalence of P-Stationary Points}

According to the previous subsection, in order to compare the stationary points of \eqref{eq:ccop} and \eqref{eq:ccdp}, it is enough to compare their P-stationary points. This is the goal of the present subsection.

For infeasible points of \eqref{eq:ccop}, we use the residual
\[
\begin{aligned}
\mathcal R_{\rm cop}(X):={}&\dist{X,\C}+\dist{0,\nabla f(X)+\overline{\mathrm{range}\ssp{\nabla h(X)}+\widehat{\N}_{\X}(X)}},\\
&X\in\X\cap\mathcal{U},
\end{aligned}
\]
and for \eqref{eq:ccdp} we set
\[
\mathcal R_{\rm cdp}(X):=\dist{0,\nabla \phi(X)+\widehat{\N}_{\X}(X)}.
\]

\begin{lem}\label{lem:construct-A}
Assume that the corresponding mapping $\mathcal{Q}$ is continuously differentiable with locally Lipschitz continuous Jacobian on $\Omega$ specified in Assumption \ref{as:f-c-X}. Then the constraint dissolving mapping $\A$ defined by \eqref{eq:A-define-1} and \eqref{eq:A-define-2} satisfies that
\begin{itemize}
\item[(1)] $\mathcal{A}$ is continuously differentiable with locally Lipschitz continuous Jacobian.
\item[(2)] For any $X \in \C$, $\mathcal{A}(X) = X$ and $\nabla \mathcal{A}(X)[\nabla h(X)] = 0$.
\item[(3)] For any $X \in \mathcal{K}$, $\nabla\mathcal{A}(X)[D]=D$ holds for any $D\in\N_\X(X)$.
\item[(4)] For any $X\in\X$, $\A(X) - X \in \mathcal{T}_{\X}(X)$.
\end{itemize}
\end{lem}

\begin{proof}
Statement (1) directly follows from Assumption \ref{as:f-c-X} (2) and the smoothness of $\mathcal{Q}$. For any $X\in\C$, it follows from $h(X)=0$ that $\A(X)=X$ and $(\nabla\A)^*(X)[D] = D - \mathcal{Q}(X)\mmp{(\nabla h)^*(X)[D]}X$ for any $D\in\Rnp$. Then \eqref{eq:A-define-2} implies
\[
(\nabla h)^*(X)\mmp{(\nabla\A)^*(X)[D]} = (\nabla h)^*(X)[D] - (\nabla h)^*(X)[D] = 0, \quad \forall D\in\Rnp,
\]
which is equivalent to $\nabla\A(X)\mmp{\nabla h(X)} = 0$. This proves (2). Moreover, taking the adjoint of $(\nabla\A)^*(X)$ yields
\begin{equation}\label{eq:nablaA}
\nabla\A(X)[D] = D - \nabla h(X)\mmp{(\mathcal{Q})^*(X)\mmp{DX\tp}}, \quad \forall D\in\Rnp,~X\in\C.
\end{equation}
For any $X\in\K$ and $D\in\N_\X(X)$, Proposition \ref{thm:nc-lr} implies $DX\tp=0$, and hence $\nabla\A(X)[D]=D$, which proves (3). Finally, for any $X\in\X$ and $t\in[0,1]$, it holds that
\[
\rank{X+t(\A(X)-X)}=\rank{\ssp{I_n-t\mathcal Q(X)[h(X)]}X}\leq \rank{X}\leq r.
\]
Therefore, $X+t(\A(X)-X)\in\X$ for any $t\in[0,1]$, which implies (4). This completes the proof.
\end{proof}

\begin{lem}\label{lem:nablaA-Pc}
Under Assumption \ref{as:f-c-X}, for any $Z\in\C$, the following hold:
\begin{enumerate}
\item[(1)] $\nabla\mathcal{A}(Z)\circ P_{\nabla h(Z)} = 0$.
\item[(2)] $\mathrm{range}\ssp{\mathrm{id}-\nabla\mathcal{A}(Z)}\subset\mathrm{range}\ssp{\nabla h(Z)}$.
\item[(3)] $\nabla\mathcal{A}(Z)\circ\nabla\mathcal{A}(Z)=\nabla\mathcal{A}(Z)$.
\end{enumerate}
\end{lem}

\begin{proof}
Statement (1) directly follows from Lemma \ref{lem:construct-A} (2). Moreover, \eqref{eq:nablaA} gives $(\mathrm{id}-\nabla\A(Z))[D]=\nabla h(Z)\mmp{(\mathcal{Q})^*(Z)\mmp{DZ\tp}}\in\mathrm{range}\ssp{\nabla h(Z)}$ for any $D\in\Rnp$, which proves (2). Combining (1) and (2), we obtain $\nabla\A(Z)\circ(\mathrm{id}-\nabla\A(Z))=\nabla\A(Z)\circ P_{\nabla h(Z)}\circ(\mathrm{id}-\nabla\A(Z))=0$, which proves (3). This completes the proof.
\end{proof}

\begin{lem}\label{lem:nablaf(z)-in-h(z)-N}
Under Assumption \ref{as:f-c-X}, for $Z \in \C$ and any set $N\subset\Rnp$, if $-\nabla\phi(Z) \in N$, then $-\nabla f(Z) \in \mathrm{range}(\nabla h(Z)) + N$.
\end{lem}

\begin{proof}
The gradient of $\phi$ is given by
\begin{equation}\label{eq:grad-phi}
\nabla \phi(X) = \nabla \mathcal{A}(X)[\nabla f(\mathcal{A}(X))] + \beta \nabla h(X)[h(X)].
\end{equation}
Since $h(Z) = 0$ and $\A(Z)=Z$, we have $\nabla\phi(Z)=\nabla \mathcal{A}(Z)[\nabla f(Z)]$. Then it follows from Lemma \ref{lem:nablaA-Pc} (2) that
\[
-\nabla f(Z) = -\nabla \phi(Z) - (\mathrm{id} - \nabla \mathcal{A}(Z))[\nabla f(Z)] \in N + \mathrm{range}(\nabla h(Z)).
\]
This completes the proof.
\end{proof}

\begin{lem}\label{lem:A(x)-x}
Under Assumption~\ref{as:f-c-X}, for any $X\in\X$ with sufficiently small $\mathrm{dist}(X,\C\cap\mathcal U)$, it holds that
\begin{itemize}
\item[(1)] $\dist{\A\ssp{X}, \C} \leq \frac{2L_{(hA)'}}{\sigma_{h'}}\dist{X, \C}^2$.
\item[(2)] $\nnp{X - \A(X)} \leq \ssp{1+L_A}\dist{X, \C}$.
\end{itemize}
\end{lem}

\begin{proof}
Let $Z \in \Pi_{\C}\ssp{X}$. By the definition of $\mathcal{V}$, we have $[X,Z]\subset\mathcal{V}$ and $[X,\A(X)]\subset\mathcal{V}$. Moreover, Lemma \ref{lem:construct-A} (2) yields $\A(Z)=Z$ and $\nabla(h\circ\A)(Z)=\nabla\A(Z)\circ\nabla h(Z)=0$. Then it holds that
\[\bal
\frac{1}{2}\sigma_{h'}\dist{\A\ssp{X}, \C} \leq{}& \nnp{h\ssp{\A\ssp{X}} - h\ssp{\A\ssp{Z}}} \\
\leq{}& \nnp{(\nabla(h\circ\A))^*(Z)\mmp{X - Z}} + L_{(hA)'}\nnp{X - Z}^2\\
={}& L_{(hA)'}\dist{X, \C}^2,
\eal\]
where the first inequality follows from Lemma \ref{lem:c-bound}, as $\A(X)\in\X$ by Lemma \ref{lem:construct-A} (4). This proves (1). Furthermore, we have
\[
\nnp{X - \A(X)} \leq \nnp{X - Z} + \nnp{\A\ssp{Z} - \A(X)} \leq \ssp{1+L_A}\dist{X, \C},
\]
which proves (2). This completes the proof.
\end{proof}

\begin{lem}\label{lem:dist-dist}
Suppose Assumption \ref{as:f-c-X} and Assumption \ref{as:global} hold. For any $X\in\X\cap\mathcal{U}$ with sufficiently large $\beta$ and sufficiently small $\mathcal R_{\rm cdp}(X)$,
\[
\dist{X, \C} \leq \frac{16\ssp{1 + L_A}}{\beta\sigma_{h'}^2}\cdot\mathcal R_{\rm cdp}(X).
\]
\end{lem}

\begin{proof}
Let $R(X) := \Pi_{\nabla \phi(X) + \widehat{\N}_{\X}(X)}\ssp{0}$, then $\nnp{R(X)}=\mathcal R_{\rm cdp}(X)$ and $Y:=R(X)-\nabla\phi(X)\in\widehat{\N}_\X(X)$. 

We first show that $\dist{X,\C}$ is sufficiently small. Since \eqref{eq:as-3-1} holds over the compact set $\mathcal{U}$, we can assume without loss of generality that $\nu\leq\sigma_{\min}(\nabla h(X))$ for any $X\in\mathcal{U}$. Then the inequality in Assumption \ref{as:global} also holds for $X\in\X\cap\mathcal{U}$ with $\rank{X}<r$, where $\widehat{\N}_{\X}(X)=\{0\}$. Together with \eqref{eq:grad-phi}, we have
\[\bal
\beta\nu\nnp{h(X)}\leq{}&\dist{\beta \nabla h(X)[h(X)], -\widehat{\N}_{\X}(X)} \\
\leq{}& \nnp{R(X) - \nabla \mathcal{A}(X)[\nabla f(\mathcal{A}(X))]}\\
\leq{}& \mathcal R_{\rm cdp}(X) + \nnp{\nabla \mathcal{A}(X)[\nabla f(\mathcal{A}(X))]}.
\eal\]
Since $\nnp{\nabla \mathcal{A}(X)[\nabla f(\mathcal{A}(X))]}$ is uniformly bounded over the compact set $\X\cap\mathcal{U}$, a sufficiently large $\beta$ and a sufficiently small $\mathcal R_{\rm cdp}(X)$ lead to a sufficiently small $\nnp{h(X)}$, and hence a sufficiently small $\dist{X,\C\cap\mathcal{U}}$ by the compactness of $\mathcal{U}$. Thus Lemma \ref{lem:c-bound} and Lemma \ref{lem:A(x)-x} are applicable at $X$.

Moreover, Lemma \ref{lem:construct-A} (4) shows that $\A(X)-X\in\mathcal{T}_\X(X)$, and hence $\inner{\A(X)-X, Y} \allowbreak \leq 0$. Then it follows from \eqref{eq:grad-phi} that
\begin{equation}\label{eq:dist-dist-1}
\begin{aligned}
\beta\inner{X-\A(X), \nabla h(X)[h(X)]} \leq{}& \inner{X-\A(X), R(X)} \\
&+ \inner{\A(X)-X, \nabla\mathcal{A}(X)[\nabla f(\mathcal{A}(X))]}.
\end{aligned}
\end{equation}
For the left-hand side of \eqref{eq:dist-dist-1}, it holds that
\[\bal
&\inner{\A(X)-X, \nabla h(X)[h(X)]} \\
\leq{}& \inner{h\ssp{\A(X)} - h(X), h(X)} + L_{h'}\|\A(X) - X\|^2\|h(X)\|\\
\leq{}& -\|h(X)\|^2 + \ssp{\frac{2M_{h'}L_{(hA)'}}{\sigma_{h'}} + L_{h'}\ssp{1+L_A}^2}\dist{X, \C}^2\|h(X)\|\\
\leq{}& -\frac{\sigma_{h'}^2}{4}\dist{X, \C}^2 + \ssp{\frac{2M_{h'}^2L_{(hA)'}}{\sigma_{h'}} + M_{h'}L_{h'}\ssp{1+L_A}^2}\dist{X,\C}^3 \\
\leq{}& -\frac{\sigma_{h'}^2}{8}\dist{X, \C}^2.
\eal\]
Here the second inequality uses $\nnp{h(\A(X))}\leq M_{h'}\dist{\A(X),\C}$ and Lemma \ref{lem:A(x)-x}, the third inequality follows from Lemma \ref{lem:c-bound} and $\nnp{h(X)}\leq M_{h'}\dist{X,\C}$, and the last inequality holds for sufficiently small $\dist{X,\C}$. For the second term in the right-hand side of \eqref{eq:dist-dist-1}, it holds that
\[\bal
&\inner{\A(X)-X, \nabla\mathcal{A}(X)[\nabla f(\mathcal{A}(X))]}\\
\leq{}& f\ssp{\A\ssp{\A(X)}} - f\ssp{\A\ssp{X}} + \frac{M_{f'}L_{A'}+M_{A'}L_{f'}L_A}{2}\nnp{\A(X)-X}^2\\
\leq{}& M_{f'}\ssp{1 + L_A}\dist{\A\ssp{X},\C} \\
&+ \frac{M_{f'}L_{A'}+M_{A'}L_{f'}L_A}{2}\ssp{1 + L_A}^2\dist{X,\C}^2 \\
\leq{}& C_1\dist{X,\C}^2,
\eal\]
where $C_1 := \frac{2M_{f'}\ssp{1 + L_A}L_{(hA)'}}{\sigma_{h'}} + \frac{M_{f'}L_{A'}+M_{A'}L_{f'}L_A}{2}\ssp{1 + L_A}^2$. Here the first inequality follows from the Lipschitz continuity of $\nabla (f\circ\A)$ over $\mathcal{V}$, and the last two inequalities use Lemma \ref{lem:A(x)-x}. Substituting these two estimates and $\inner{X-\A(X), R(X)} \leq \ssp{1 + L_A}\dist{X,\C}\mathcal R_{\rm cdp}(X)$ into \eqref{eq:dist-dist-1}, we obtain
\[
\ssp{\frac{\beta\sigma_{h'}^2}{8}-C_1}\dist{X,\C}^2 \leq \ssp{1 + L_A}\dist{X,\C}\mathcal R_{\rm cdp}(X).
\]
Therefore, for any $\beta\geq\frac{16C_1}{\sigma_{h'}^2}$, it holds that $\dist{X, \C} \leq \frac{16\ssp{1 + L_A}}{\beta\sigma_{h'}^2}\mathcal R_{\rm cdp}(X)$. This completes the proof.
\end{proof}

\begin{theo}\label{thm:ccop-ccdp}
Under Assumption \ref{as:f-c-X}, any M-stationary point of \eqref{eq:ccop} in $\mathcal{U}$ is an M-stationary point of \eqref{eq:ccdp}.
\end{theo}

\begin{proof}
Let $X\in\K\cap\mathcal{U}$ be an M-stationary point of \eqref{eq:ccop}. By the same argument as in the proof of Lemma \ref{lem:N-in-range-h}, which does not rely on $\rank{X}<r$, it holds that $\N_{\C}(X)\cap\N_{\X}(X)=\{0\}$, and thus \cite[Theorem 6.42]{rockafellar1998variational} yields $\N_{\K}(X)\subset\mathrm{range}(\nabla h(X)) + \N_{\X}(X)$. Hence there exist $D_1\in\mathrm{range}(\nabla h(X))$ and $D_2\in\N_{\X}(X)$ such that $0 = \nabla f(X) + D_1+D_2$. Applying $\nabla\A(X)$ on both sides, it follows from Lemma \ref{lem:construct-A} (2)--(3) that $0 = \nabla\A(X)[\nabla f(X)] + D_2$. Together with \eqref{eq:grad-phi}, $h(X)=0$ and $\A(X)=X$, we have $-\nabla \phi(X) = -\nabla\A(X)[\nabla f(X)] = D_2\in\N_{\X}(X)$, which shows that $X$ is an M-stationary point of \eqref{eq:ccdp}.
\end{proof}

\begin{lem}\label{lem:dist-dist-2}
Suppose Assumption \ref{as:f-c-X} and Assumption \ref{as:global} hold. Then there exist constants $\gamma>0$ and $\beta_0>0$ such that, for any $\beta>\beta_0$ and any $X\in\X\cap\mathcal{U}$ with sufficiently small $\mathcal R_{\rm cdp}(X)$,
\[
\mathcal R_{\rm cop}(X)\leq \left(1+\frac{\gamma}{\beta}\right)\mathcal R_{\rm cdp}(X).
\]
\end{lem}

\begin{proof}
Since the distance to a set is unchanged after taking closure, it suffices to estimate the distance to $\nabla f(X)+\mathrm{range}\ssp{\nabla h(X)}+\widehat{\N}_{\X}(X)$. Let $Z\in\Pi_{\C}(X)$ and $G(X):=\nabla\A(X)[\nabla f(\A(X))]$. The Lipschitz continuity of $\nabla\A$, $\A$, and $\nabla f$ over $\mathcal{V}$ yields a constant $C_G>0$ such that $\|G(X)-G(Z)\|\leq C_G\|X-Z\|$. Moreover, since $\nabla h$ is of full rank and Lipschitz continuous over $\mathcal{V}$, the projection $P_{\nabla h(\cdot)}$ is Lipschitz continuous over $\mathcal{V}$. Hence there exists $C_H>0$ such that $\dist{W,\mathrm{range}(\nabla h(X))}\leq C_H\|X-Z\|$ for any $W\in\mathrm{range}(\nabla h(Z))$ with $\|W\|\leq (1+M_{A'})M_{f'}$. Notice that $\nabla f(Z)-G(Z)=(\mathrm{id}-\nabla\A(Z))[\nabla f(Z)]$ is such a $W$ by Lemma \ref{lem:nablaA-Pc} (2). Then it follows from \eqref{eq:grad-phi} that
\[\bal
&\mathcal R_{\rm cdp}(X)
\geq \dist{0,G(X)+\mathrm{range}\ssp{\nabla h(X)}+\widehat{\N}_{\X}(X)}\\
\geq{}& \dist{0,G(Z)+\mathrm{range}\ssp{\nabla h(X)}+\widehat{\N}_{\X}(X)}-C_G\|X-Z\|\\
\geq{}& \dist{0,\nabla f(Z)+\mathrm{range}\ssp{\nabla h(X)}+\widehat{\N}_{\X}(X)}-(C_G+C_H)\|X-Z\|\\
\geq{}& \dist{0,\nabla f(X)+\mathrm{range}\ssp{\nabla h(X)}+\widehat{\N}_{\X}(X)}\\
&-(C_G+C_H+L_{f'})\dist{X,\C}.
\eal\]
Here the first inequality uses $\beta\nabla h(X)[h(X)]\in\mathrm{range}\ssp{\nabla h(X)}$, and the third inequality follows from the definition of $C_H$. Combining this with Lemma \ref{lem:dist-dist}, we obtain
\[\bal
\mathcal R_{\rm cop}(X) \leq{}& \ssp{1+C_G+C_H+L_{f'}}\dist{X,\C} + \mathcal R_{\rm cdp}(X)\\
\leq{}& \left(1+\frac{16(1+C_G+C_H+L_{f'})(1+L_A)}{\beta\sigma_{h'}^2}\right)\mathcal R_{\rm cdp}(X).
\eal\]
Then the proof is completed by choosing $\gamma:=\frac{16(1+C_G+C_H+L_{f'})(1+L_A)}{\sigma_{h'}^2}$.
\end{proof}

\begin{sloppypar}
The following theorem characterizes the relationship between B-stationarity of \eqref{eq:ccdp} and the infeasible residual of \eqref{eq:ccop}.
\end{sloppypar}

\begin{theo}\label{thm:ccdp-ccop-ep}
Suppose Assumption \ref{as:f-c-X} and Assumption \ref{as:global} hold. There exist constants $\gamma>0$ and $\beta_0>0$ such that, for sufficiently small $\epsilon>0$, when $\beta>\beta_0$, any point $Y\in\X\cap\mathcal{U}$ satisfying $\mathcal R_{\rm cdp}(Y)\leq \epsilon$ also satisfies $\mathcal R_{\rm cop}(Y)\leq (1+\gamma/\beta)\epsilon$.
\end{theo}

Setting $\epsilon=0$ yields the following exact stationarity result.

\begin{theo}
\label{thm:ccdp-ccop}
Suppose Assumption \ref{as:f-c-X} and Assumption \ref{as:global} hold. Then there exists $\beta_0>0$ such that for all $\beta > \beta_0$, within $\mathcal{U}$, any B-stationary point of \eqref{eq:ccdp} is also a B-stationary point of \eqref{eq:ccop}.
\end{theo}

\begin{proof}
Let $X\in\X\cap\mathcal{U}$ be a B-stationary point of \eqref{eq:ccdp}, i.e., $\mathcal R_{\rm cdp}(X)=0$. Then Lemma \ref{lem:dist-dist-2} implies $\mathcal R_{\rm cop}(X)=0$, and hence $X\in\K$ and $0\in\nabla f(X)+\overline{\mathrm{range}\ssp{\nabla h(X)}+\widehat{\N}_{\X}(X)}$. Since Theorem \ref{thm:bp-normal-ccop} shows that $\mathrm{range}\ssp{\nabla h(X)}+\widehat{\N}_{\X}(X)=\widehat{\N}_{\K}(X)$ is closed, we have $-\nabla f(X)\in\widehat{\N}_{\K}(X)$. This completes the proof.
\end{proof}

We are now ready to state the main equivalence result.

\begin{theo}\label{thm:ccdp=ccop}
Under Assumption \ref{as:f-c-X} and Assumption \ref{as:global}, there exists $\beta_0>0$ such that, for all $\beta>\beta_0$, \eqref{eq:ccdp} and \eqref{eq:ccop} share the identical P-stationary points in $\mathcal{U}$.
\end{theo}

\begin{proof}
Let $\beta_0$ be the constant in Theorem \ref{thm:ccdp-ccop}. Suppose $X\in\mathcal{U}$ is a P-stationary point of \eqref{eq:ccdp}, then $X$ is also a B-stationary point of \eqref{eq:ccdp}. Hence Theorem \ref{thm:ccdp-ccop} and Theorem \ref{thm:bp-normal-ccop} imply that $X$ is a B-stationary point, and thus a P-stationary point, of \eqref{eq:ccop}.

Conversely, suppose $X\in\mathcal{U}$ is a P-stationary point of \eqref{eq:ccop}. Then Theorem \ref{thm:bp-normal-ccop} yields $D_1\in\mathrm{range}\ssp{\nabla h(X)}$ and $D_2\in\widehat{\N}_{\X}(X)$ such that $-\nabla f(X)=D_1+D_2$. Applying $\nabla\A(X)$ on both sides, it follows from Lemma \ref{lem:construct-A} (2)--(3) and \eqref{eq:grad-phi} that
\[
-\nabla\phi(X) = -\nabla\A(X)[\nabla f(X)] = D_2\in\widehat{\N}_{\X}(X)=\widehat{\widehat{\N}}_{\X}(X),
\]
where the last equality follows from the discussion below Proposition \ref{thm:nc-lr}. Therefore, $X$ is a P-stationary point of \eqref{eq:ccdp}. This completes the proof.
\end{proof}

Theorem \ref{thm:ccdp=ccop} yields the complete picture: for sufficiently large $\beta$, problems \eqref{eq:ccop} and \eqref{eq:ccdp} share exactly the same P-stationary points in $\mathcal{U}$. By Theorem \ref{thm:bp-normal-ccop}, this is also the set of B-stationary points of \eqref{eq:ccop}, so that no distinction between these stationarity notions is needed for the coupled problem.

\section{Algorithm Framework}\label{sec:ALG}

This section presents an algorithmic framework for solving the penalized bounded-rank optimization problem \eqref{eq:ccdp}. We employ the projected gradient descent (PGD) method, which has demonstrated convergence to strong stationary points for problems with non-convex constraints under mild assumptions. We first present the algorithm and then provide a detailed convergence analysis.

\subsection{PGD Framework}

The projected gradient descent algorithm solves \eqref{eq:ccdp} by iteratively performing gradient descent steps followed by projections onto the bounded-rank set. The projection operator $\Pi_{\Rnp_{\leq r}}$ maps a matrix $X \in \Rnp$ to the set of closest approximations in $\Rnp_{\leq r}$ under the Frobenius norm. This projection can be computed straightforwardly using the singular value decomposition (SVD). Given $X = U \Sigma V\tp$ with singular values $\sigma_1 \geq \sigma_2 \geq \cdots \geq \sigma_{\min(n,p)}$, the projection is obtained by retaining only the largest $r$ singular values $U_{[:,1:r]} \Sigma_{[1:r,1:r]} V_{[:,1:r]}\tp \in \Pi_{\Rnp_{\leq r}}(X)$.

We employ a nonmonotone projected gradient algorithm incorporating backtracking line search. This method supports adaptive step-sizes, thereby enabling the avoidance of inferior local minima. The algorithm is detailed in Algorithm \ref{alg:pgd}.

\begin{algorithm}[t]
\caption{Projected Gradient Descent Method for \eqref{eq:ccdp}}
\label{alg:pgd}
\KwIn{Initial point $X_0 \in \Rnp_{\leq r}$, parameters $\bar{\alpha} > \underline{\alpha} > 0$, $\delta \in (0,1)$, $c \in (0,1)$, tolerance $\epsilon > 0$.}
\KwOut{Approximate solution $X_k$.}
Initialize $\mu_0 = \phi(X_0)$, $k := 0$\;
\While{$\dist{-\nabla\phi(X_k), \widehat{\widehat{\N}}_{\Rnp_{\leq r}}(X_k)}\geq\epsilon$}{
    Update reference value $\mu_k$ using nonmonotonicity rule\;
    Set $\alpha \in \mmp{\underline{\alpha}, \bar{\alpha}}$\;
    Compute $Y \in \Pi_{\Rnp_{\leq r}}\ssp{X_k - \alpha \nabla \phi(X_k)}$\;
    \While{$\phi(Y) > \mu_k + c \langle \nabla \phi(X_k), Y - X_k \rangle$}{
        $\alpha := \delta \alpha$\;
        Compute $Y \in \Pi_{\Rnp_{\leq r}}\ssp{X_k - \alpha \nabla \phi(X_k)}$\;
    }
    $X_{k+1} := Y$\;
    $k := k + 1$\;
}
\end{algorithm}

The nonmonotonicity rule allows the algorithm to accept increases in the objective function value. Two widely used rules are:

\noindent\textbf{Max rule:} $\mu_k = \max\limits_{j \in \{\max\{0, k-L\}, \ldots, k\}} \phi(X_j)$, where $L$ controls the memory length.

\noindent\textbf{Average rule:} $\mu_k = (1-p)\mu_{k-1} + p\phi(X_k)$, where $p \in (0,1)$ controls the averaging weight.

The stopping condition $\dist{-\nabla \phi(X_k), \widehat{\widehat{\N}}_{\Rnp_{\leq r}}(X_k)}<\epsilon$ ensures that the algorithm terminates at a point satisfying the $\epsilon$-P-stationarity condition (which is equivalent to $\epsilon$-B-stationarity for $\Rnp_{\leq r}$), a strong necessary condition for local optimality in differentiable problems on non-convex sets.

\subsection{Convergence Analysis}

We now establish the main convergence result for the projected gradient method on $\Rnp_{\leq r}$.

\begin{theo}[Convergence of PGD for Bounded-Rank Optimization]\label{thm:pgd-convergence}
Consider the sequence $\{X_k\}$ generated by Algorithm \ref{alg:pgd} with exact projections when applied to problem \eqref{eq:ccdp}. Then under Assumption \ref{as:f-c-X} and Lemma \ref{lem:construct-A} (1),
\begin{itemize}
\item[(1)] If the sequence is finite, then its last element is $\epsilon$-P-stationary for \eqref{eq:ccdp}.
\item[(2)] If the theoretical algorithm is run with $\epsilon=0$ and the sequence is infinite, then all of its accumulation points are P-stationary for \eqref{eq:ccdp}.
\end{itemize}
\end{theo}

\begin{proof}
Finite termination is exactly the stopping criterion of Algorithm \ref{alg:pgd}. For the infinite sequence with $\epsilon=0$, the result follows from \cite[Theorem 1.2]{olikier2024projected} applied to the exact projected-gradient step and the stated nonmonotone line-search rule. The key ingredients are the locally Lipschitz continuity of $\nabla \phi$, which follows from Assumption \ref{as:f-c-X} together with the locally Lipschitz continuous Jacobian of $\A$ in Lemma \ref{lem:construct-A} (1), and the equality $\widehat{\N}_{\Rnp_{\leq r}}(X)=\widehat{\widehat{\N}}_{\Rnp_{\leq r}}(X)$ for $X\in\Rnp_{\leq r}$ established below Proposition \ref{thm:nc-lr}.
\end{proof}

Theorem \ref{thm:pgd-convergence} is significant because P-stationarity represents the strongest necessary condition for local optimality that can reasonably be expected for problem \eqref{eq:ccdp} \cite[Theorem 2.5]{olikier2024projected}.

\begin{coro}\label{coro:distance}
Under Assumption \ref{as:f-c-X} and Lemma \ref{lem:construct-A} (1), if the exact-projection sequence $\{X_k\}$ generated by Algorithm \ref{alg:pgd} with $\epsilon=0$ is bounded, then \[\lim\limits_{k \to \infty} \dist{-\nabla \phi(X_k), \widehat{\widehat{\N}}_{\Rnp_{\leq r}}(X_k)} = 0.\]
\end{coro}

\begin{proof}
This is the stationarity-residual convergence conclusion in the PGD analysis of \cite[Proposition 6.4]{olikier2024projected}, specialized to $\Rnp_{\leq r}$ and to $\phi$.
\end{proof}

Corollary \ref{coro:distance} provides a quantitative measure of convergence, showing that not only do the iterates accumulate to stationary points, but the stationarity measure itself converges to zero as well.

\subsection{Acceleration and Feasibility Improvement}

As mentioned in \cite{xiao2025exact}, the iterative points generated by minimizing CDF generally exhibit stability and feasibility at the same order of magnitude. In certain scenarios with stringent feasibility requirements, it is necessary to further enhance the feasibility performance. This section addresses the aforementioned issue and presents an acceleration scheme for Algorithm \ref{alg:pgd}, while ensuring that a stationary point with high feasibility is obtained upon algorithm termination.

An intuitive approach to achieve this objective is to update $X_k:=\mathcal{A}(X_k)$. According to Lemma \ref{lem:A(x)-x} (1), the violation of the equality constraint is reduced by an order following this step. The subsequent proposition shows that this step not only does not increase $\phi$, but also achieves a certain acceleration effect for convergence.

\begin{prop}\label{prop:fi}
Under Assumption \ref{as:f-c-X} and Assumption \ref{as:global}, there exists $\delta>0$ such that, for sufficiently large $\beta$, there exists $C>0$ satisfying $\phi\ssp{\A(X)} \leq \phi\ssp{X} - C\cdot\dist{X, \C}^2$ for any $X\in\X\cap\mathcal{U}$ with $\dist{X,\C}\leq\delta$.
\end{prop}

\begin{proof}
By the compactness of $\mathcal{U}$, we can choose $\delta>0$ sufficiently small such that Lemma \ref{lem:c-bound} and Lemma \ref{lem:A(x)-x} are applicable at any $X\in\X\cap\mathcal{U}$ with $\dist{X,\C}\leq\delta$, and
\[
\begin{aligned}
\nnp{h(\A(X))}\leq{}& M_{h'}\dist{\A(X),\C}
\leq\frac{2M_{h'}L_{(hA)'}}{\sigma_{h'}}\dist{X,\C}^2\\
\leq{}&\frac{\sigma_{h'}}{4}\dist{X,\C}\leq\frac{1}{2}\nnp{h(X)}.
\end{aligned}
\]
Then it holds that
\[\bal
&\phi\ssp{X} - \phi\ssp{\A(X)} = f\ssp{\A(X)} - f\ssp{\A\ssp{\A(X)}} + \frac{\beta}{2}\ssp{\nnp{h(X)}^2 - \nnp{h\ssp{\A(X)}}^2}\\
\geq{}& -M_{f'}\ssp{1+L_A}\dist{\A(X), \C} + \frac{\beta}{4}\nnp{h(X)}^2 \\
\geq{}& \ssp{\frac{\beta\sigma_{h'}^2}{16} - \frac{2M_{f'}\ssp{1+L_A}L_{(hA)'}}{\sigma_{h'}}}\dist{X, \C}^2.
\eal\]
Here the first inequality uses Lemma \ref{lem:A(x)-x} (2) at $\A(X)$ and $\nnp{h(\A(X))}\leq\frac{1}{2}\nnp{h(X)}$, and the second inequality follows from Lemma \ref{lem:c-bound} and Lemma \ref{lem:A(x)-x} (1). Therefore, for any $\beta\geq\frac{64M_{f'}(1+L_A)L_{(hA)'}}{\sigma_{h'}^3}$, the assertion holds with $C := \frac{\beta\sigma_{h'}^2}{32}$.
\end{proof}

Combining the acceleration step, we state the complete algorithm for solving \eqref{eq:ccop} as Algorithm \ref{alg:CDF-PGD}. The Barzilai-Borwein (BB) step-sizes are utilized to enhance the convergence rate. Specifically, set $S_{k-1}:=X_k-X_{k-1}$ and $Z_{k-1}:=\nabla\phi\ssp{X_k}-\nabla\phi\ssp{X_{k-1}}$, then the alternative BB step-size is
\begin{equation*}
\alpha^\mathrm{BB}_k :=
\begin{cases}
\frac{\inner{S_{k-1},S_{k-1}}}{\left|\inner{S_{k-1},Z_{k-1}}\right|}\quad \text{for even }k\\
\frac{\left|\inner{S_{k-1},Z_{k-1}}\right|}{\inner{Z_{k-1},Z_{k-1}}}\quad \text{for odd }k
\end{cases}
,\quad k\in\bb{N}.
\end{equation*}

\begin{algorithm}[t]
\caption{Constraint Dissolving Function Projected Gradient Descent (CDF-PGD) Method for \eqref{eq:ccop}}
\label{alg:CDF-PGD}
\KwIn{$f$, $h$ and $r$.}
\KwOut{$X_k$.}
Construct the CDF $\phi$\;
Initialize $X_0 \in \Rnp_{\leq r}$, $\bar{\alpha} > \underline{\alpha} > 0$, $\delta \in (0,1)$, $c \in (0,1)$, $\eta > 0$, $\delta_{\eta} \in (0, 1)$, tolerance $\epsilon > 0$, $\mu_0 = \phi(X_0)$, and set $k := 0$\;
\While{$\dist{-\nabla \phi(X_k), \widehat{\widehat{\N}}_{\Rnp_{\leq r}}(X_k)}\geq\epsilon$}{
    \If{$\dist{-\nabla \phi(X_k), \widehat{\widehat{\N}}_{\Rnp_{\leq r}}(X_k)}<\eta$}{
        \If{$\phi\ssp{\A(X_k)}<\phi\ssp{X_k}$}{
            $X_k := \A(X_k)$\;
        }
        $\eta := \delta_{\eta}\eta$\;
    }
    Update reference value $\mu_k$ using nonmonotonicity rule\;
    \eIf{$k > 0$}{
        Set $\alpha:=\max\ssp{\underline{\alpha},\min\ssp{\bar{\alpha},\alpha^\mathrm{BB}_k}}$\;
    }
    {
        Set $\alpha:=\alpha_0$\;
    }
    Compute $Y \in \Pi_{\Rnp_{\leq r}}\ssp{X_k - \alpha \nabla \phi(X_k)}$\;
    \While{$\phi(Y) > \mu_k + c \langle \nabla \phi(X_k), Y - X_k \rangle$}{
        $\alpha := \delta \alpha$\;
        Compute $Y \in \Pi_{\Rnp_{\leq r}}\ssp{X_k - \alpha \nabla \phi(X_k)}$\;
    }
    $X_{k+1} := Y$\;
    $k := k + 1$\;
}
\end{algorithm}
Algorithm \ref{alg:CDF-PGD} is a practical variant of Algorithm \ref{alg:pgd}. The convergence guarantee in Theorem \ref{thm:pgd-convergence} applies to the exact-projection PGD core; the additional feasibility-improvement step is accepted only when it decreases $\phi$, and its local descent behavior is described in Proposition \ref{prop:fi}.

\subsection{Computational Complexity Analysis}

In this subsection, we provide a detailed per-iteration complexity analysis of CDF-PGD and SD-RGD algorithms with explicit asymptotic constants. We use the convention that a real multiplication and a real addition each count as one floating-point operation (flop).

Let $\mathcal{O}_\psi$ denote the flop counts for evaluating $\psi(X)$ for any mapping $\psi$. We denote by $N_{\mathrm{ls}}$ the average number of line search trials per iteration, typically $N_{\mathrm{ls}} \in [1, 10]$. We recall standard flop counts: matrix-matrix multiplication $A \in \mathbb{R}^{p \times q}$ times $B \in \mathbb{R}^{q \times s}$ costs $2pqs$ flops; QR factorization of $A \in \mathbb{R}^{p \times q}$ with $p \geq q$ costs $4pq^2 - \frac{4}{3}q^3 \approx 4pq^2$ flops; SVD of $A \in \mathbb{R}^{p \times q}$ with $p \geq q$ costs approximately $14pq^2$ flops; matrix inversion of $A \in \mathbb{R}^{q \times q}$ costs approximately $2q^3$ flops.

The CDF-PGD algorithm performs projected gradient descent on the constraint dissolving function $\phi(X) = f(\mathcal{A}(X)) + \frac{\beta}{2}\|h(X)\|^2$ with rank constraint. Computing $\nabla \phi(X)$ requires evaluating the transposed Jacobian $\nabla\mathcal{A}(X)$, the gradient $\nabla f(\mathcal{A}(X))$, and the penalty term. The total gradient computation cost is approximately $\mathcal{O}_{\nabla A} + \mathcal{O}_{\nabla f} + \mathcal{O}_{\nabla h} + \mathcal{O}_{h}$ flops.

The projection onto the rank-$r$ set is implemented via LMSVD (Limited Memory Block Krylov Subspace Optimization for SVD) \cite{liu2013lmsvd}. The convergence analysis assumes an exact best-rank-$r$ projection, while LMSVD is used as an efficient numerical routine to compute this projection to high accuracy. If an inexact projection is used, the standard projection-error condition must be added to the convergence assumptions. According to the complexity analysis of LMSVD, let $k \approx 2r$ be the working subspace size and $M$ be the memory parameter (typically $M \in [3, 5]$). Each LMSVD iteration consists of:
\begin{itemize}
\item[(1)] Matrix-block multiplications $A Y$ and $X^\top A$ where $Y \in \mathbb{R}^{p \times k}$: approximately $4npk \approx 8npr$ flops.
\item[(2)] QR factorization of $n \times k$ matrix: approximately $4nk^2 \approx 16nr^2$ flops.
\item[(3)] Subspace optimization (finding orthonormal basis, solving small eigenvalue problems): approximately $4nk^2(1+M)^2 + \mathcal{O}(k^3(1+M)^3)$ flops.
\end{itemize}
As noted in the LMSVD paper, when $M, k \ll n$, the subspace optimization overhead $O(nk^2(1+M)^2) \approx O(nr^2)$ is dominated by the matrix-block multiplication cost $O(npk) \approx O(npr)$. Let $N_{\mathrm{lmsvd}}$ denote the number of LMSVD iterations (typically $N_{\mathrm{lmsvd}} \in [1, 10]$ depending on the matrix structure and tolerance). The total projection cost is approximately $\mathcal{O}_{\mathrm{proj}}^{\mathrm{CDF-PGD}} \approx N_{\mathrm{lmsvd}} \cdot 8npr \text{ flops}$.

Each line search trial involves: (1) a gradient descent step $X - \alpha \nabla \phi(X)$ with $np$ flop; a rank-$r$ projection via LMSVD with $N_{\mathrm{lmsvd}} \cdot 8npr$ flops; a function evaluation $\phi(X_{\mathrm{new}})$ with $\mathcal{O}_f + \mathcal{O}_{\mathcal{A}} + \mathcal{O}_h$ flops. With $N_{\mathrm{ls}}$ line search trials, the total line search cost is approximately $\mathcal{O}_{\mathrm{ls}}^{\mathrm{CDF-PGD}} \approx N_{\mathrm{ls}} \cdot \bigl(N_{\mathrm{lmsvd}} \cdot 8npr + \mathcal{O}_f + \mathcal{O}_{\mathcal{A}} + \mathcal{O}_h\bigr) \text{ flops}$.

Combining all components, the total per-iteration flop count for CDF-PGD is
\[
\mathcal{O}_{\mathrm{CDF-PGD}} \approx \mathcal{O}_{\nabla A} + \mathcal{O}_{\nabla f} + \mathcal{O}_{\nabla h} + \mathcal{O}_{h} + N_{\mathrm{ls}} \cdot \bigl(N_{\mathrm{lmsvd}} \cdot 8npr + \mathcal{O}_f + \mathcal{O}_{\mathcal{A}} + \mathcal{O}_h\bigr).
\]
When $\mathcal{O}_{\mathcal{A}},\allowbreak \mathcal{O}_{\nabla\mathcal{A}},\allowbreak \mathcal{O}_f,\allowbreak \mathcal{O}_{\nabla f},\allowbreak \mathcal{O}_h,\allowbreak \mathcal{O}_{\nabla h}$ are all $\mathcal{O}\ssp{np}$, the dominant term is $8 N_{\mathrm{ls}} N_{\mathrm{lmsvd}} \cdot npr$ flops.

The SD-RGD algorithm operates on the space-decoupling manifold $\mathcal{M}_h$ with factorized representation $X = HV^\top$, where $H \in \mathbb{R}^{n \times r}$ and $V \in \mathrm{St}(p, r)$. The projector $G = I_p - VV^\top$ can either be stored explicitly as a $p \times p$ matrix or computed on-the-fly. However, even with implicit $G$, the computation of the Riemannian gradient of SD-RGD still involves terms such as $\Pi_{\mathcal{T}_{\mathcal{H}^r}(X)}\nabla f(X)V$, which requires at least $\mathcal{O}\ssp{npr}$ flops per operation, not to mention the vector transports and retraction operations in the space-decoupling framework \cite{yang2026space}, which require at least $\mathcal{O}\ssp{pr^2 + r^3}$ flops with large asymptotic constants.

\section{Numerical Experiments}\label{sec:NUM}

In this section, we present numerical experiments to evaluate the performance of Algorithm \ref{alg:CDF-PGD} on the four applications introduced in Section \ref{sec:INTRO}. It is worth mentioning that Algorithm \ref{alg:CDF-PGD} is abbreviated as CDF-PGD for all the tables and figures throughout this section.

For spherical data fitting and graph similarity measuring, we compare CDF-PGD with the Riemannian gradient descent method and the Riemannian trust-region method in the SD framework \cite{yang2026space} (SD-RGD and SD-RTR), and with the augmented Lagrangian method in \cite{jia2023augmented} adapted to the bounded-rank set, whose subproblems are solved by the projected gradient descent method (ALM-PGD). Moreover, we test two factorized formulations of \eqref{eq:ccop}, which are solved by the SLSQP and \texttt{trust-constr} (abbreviated as TC) solvers in SciPy. Here EQ1 substitutes $X=UV\tp$ into the equality constraints, while EQ2 further imposes $V\tp V=I_r$. For these two applications, all methods start from the same initial point. We assess the returned points using the stationarity residual $\mathrm{Res}:=\mathrm{dist}\!\left(-\nabla f(X_k),\widehat{\N}_{\X}(X_k)+\mathrm{range}(\nabla h(X_k))\right)$ and the constraint violation $\mathrm{Vio}:=\nnp{h(X_k)}$. CDF-PGD, SD-RGD, SD-RTR, and ALM-PGD stop when both $\mathrm{Res}\leq 10^{-4}$ and $\mathrm{Vio}\leq 10^{-6}$, or when the iteration or time limit is reached. For the factorized formulations, SLSQP and \texttt{trust-constr} use their native stopping criteria, subject to the same iteration and time limits as CDF-PGD in the corresponding comparison. By Theorem \ref{thm:bp-normal-ccop}, Res equals $\dist{-\nabla f(X_k),\widehat{\widehat{\N}}_{\K}(X_k)}$ whenever $X_k\in\K\cap\mathcal{U}$, and hence measures the P-stationarity of \eqref{eq:ccop}. In the tables, we report Res, Vio, the number of iterations (Iter), and the CPU time in seconds (Time) at the returned points. For SD-RTR and ALM-PGD, Iter counts all the trust-region iterations and the total number of inner iterations, respectively. The superscripts C, I, and T on Iter indicate that the method terminates by the above stopping criterion, the iteration limit, and the time limit, respectively, while the superscript A indicates that the solver terminates by its own stopping criterion without satisfying the above one.

Unless otherwise stated, we set $\beta=1$ and $\alpha_0=0.1$ for CDF-PGD. In both CDF-PGD and SD-RGD, the BB step-sizes are safeguarded by $\underline{\alpha}=10^{-8}$ and $\bar{\alpha}=10^2$, and the nonmonotone line search adopts the memory length $10$, $c=10^{-4}$, and $\delta=0.8$. For the feasibility improvement step in CDF-PGD, we set the initial threshold $\eta=10^9$ and $\delta_{\eta}=0.9$. For SD-RGD and SD-RTR, the metric parameters are set to $0.5$ and $10$, respectively, and the initial trust-region radius of SD-RTR is set to $0.1$. For ALM-PGD, the subproblems are solved by projected gradient descent with monotone line search, where the tolerance decreases from $10^{-1}$ to $10^{-8}$. Moreover, all the singular value decompositions in the tested methods, including the projections onto $\X$, are computed by LMSVD \cite{liu2013lmsvd}.

All the numerical experiments are conducted in Python 3.13 (with NumPy 2.3.5 and SciPy 1.17.0 installed from the conda-forge channel) on a workstation with two Intel(R) Xeon(R) Gold 5317 processors (3.00 GHz $\times$ 12, 18M Cache) and 512 GB RAM under Ubuntu 20.04.1. All the experiments are run in a single thread. The source code for reproducing the numerical experiments is publicly available at \url{https://github.com/wangjiaqi-amss/cdf-pgd.git}.

\subsection{Spherical Data Fitting}

In this subsection, we test the performance of CDF-PGD on the spherical data fitting problem in Section \ref{sec:INTRO}. In our numerical experiments, we first construct a rank-$r$ matrix as the product of a Gaussian random matrix in $\bb{R}^{n\times r}$, whose columns are scaled geometrically from $1$ to $10^{-3}$, and the transpose of a random matrix in $\bb{R}^{p\times r}$ with orthonormal columns, and then normalize its rows. Then the data matrix $A$ is obtained by adding a rank-$r$ Gaussian perturbation with Frobenius norm $0.01\sqrt{n}$ to this matrix and normalizing its rows again. The initial point $X_0$ is constructed as the product of a Gaussian random matrix in $\bb{R}^{n\times r}$ with normalized rows and the transpose of a random matrix in $\bb{R}^{p\times r}$ with orthonormal columns, and hence $X_0\in\K$. For EQ2, the constraint $V\tp V=I_r$ reduces the equality constraints to $\diag{UU\tp}=\mathbf{1}_n$.

In the comparison with the factorized formulations, we test the instances with $(n,p,r)$ $\in$ $\{(50,50,5)$, $(100,100,10)$, $(200,200,20)\}$, and set the maximum number of iterations to $1000$ and the time limit to $60$ seconds. For SLSQP and TC, we provide the analytic gradients and Jacobians, and set all their tolerances to $10^{-10}$. In the comparison with SD-RGD, SD-RTR, and ALM-PGD, we test the larger instances in Table \ref{tab:scale}, and set the maximum number of iterations to $300$ and the time limit to $600$ seconds for $(n,p,r)=(5000,5000,50)$ and $120$ seconds otherwise.

\begin{table}[htbp]
\centering\small
\setlength{\tabcolsep}{3pt}
\renewcommand{\arraystretch}{0.8}
\begin{tabular}{@{}llrrrrr@{}}
\toprule
$(n,p,r)$ & Metric & CDF-PGD & EQ1-SLSQP & EQ1-TC & EQ2-SLSQP & EQ2-TC \\
\midrule
\multirow{4}{*}{$(50,50,5)$}
 & Res      & 4.46e-11  & 7.91e-03  & 2.90e-01  & 6.25e-06  & 6.31e-02  \\
 & Vio      & 7.40e-10  & 2.41e-06  & 1.54e-09  & 1.96e-12  & 1.07e-09  \\
 & Iter     & $9^{\mathrm{C}}$ & $1000^{\mathrm I}$ & $1000^{\mathrm I}$ & $411^{\mathrm{C}}$ & $1000^{\mathrm I}$ \\
 & Time (s) & 0.040 & 11.506 & 2.455 & 4.911 & 2.824 \\
\midrule
\multirow{4}{*}{$(100,100,10)$}
 & Res      & 7.61e-11  & 2.35e+00  & 5.21e-01  & 4.23e-01  & 1.47e-01  \\
 & Vio      & 1.29e-08  & 2.03e-01  & 7.89e-07  & 7.33e-03  & 1.65e-09  \\
 & Iter     & $8^{\mathrm{C}}$ & $113^{\mathrm T}$ & $1000^{\mathrm I}$ & $92^{\mathrm T}$ & $1000^{\mathrm I}$ \\
 & Time (s) & 0.054 & 60.000 & 45.885 & 60.000 & 37.177 \\
\midrule
\multirow{4}{*}{$(200,200,20)$}
 & Res      & 1.23e-10  & 1.19e+01  & 6.86e+00  & 1.19e+01  & 1.15e+01  \\
 & Vio      & 2.14e-08  & 2.58e-15  & 5.46e-03  & 2.58e-15  & 2.97e-02  \\
 & Iter     & $9^{\mathrm{C}}$ & $0^{\mathrm T}$ & $24^{\mathrm T}$ & $0^{\mathrm T}$ & $23^{\mathrm T}$ \\
 & Time (s) & 0.099 & 60.000 & 60.000 & 60.000 & 60.000 \\
\bottomrule
\end{tabular}
\caption{The comparison between CDF-PGD and the factorized formulations for spherical data fitting.}
\label{tab:eq}
\end{table}

\begin{table}[htbp]
\centering\small
\setlength{\tabcolsep}{3pt}
\renewcommand{\arraystretch}{0.8}
\begin{tabular}{@{}llrrrr@{}}
\toprule
$(n,p,r)$ & Metric & CDF-PGD & SD-RGD & SD-RTR & ALM-PGD \\
\midrule
\multirow{4}{*}{$(500,500,10)$}
 & Res & 6.99e-11 & 1.16e-03 & 3.72e-05 & 1.96e-04 \\
 & Vio & 4.92e-09 & 7.75e-15 & 5.61e-15 & 3.21e-06 \\
 & Iter & $9^{\mathrm{C}}$ & $300^{\mathrm{I}}$ & $53^{\mathrm{C}}$ & $300^{\mathrm{I}}$ \\
 & Time (s) & 0.204 & 2.070 & 1.907 & 2.809 \\
\midrule
\multirow{4}{*}{$(1000,1000,25)$}
 & Res & 7.07e-12 & 4.11e-03 & 3.75e-05 & 1.08e-03 \\
 & Vio & 1.19e-09 & 1.19e-14 & 1.39e-14 & 8.12e-06 \\
 & Iter & $9^{\mathrm{C}}$ & $300^{\mathrm{I}}$ & $58^{\mathrm{C}}$ & $300^{\mathrm{I}}$ \\
 & Time (s) & 1.106 & 10.408 & 23.806 & 17.522 \\
\midrule
\multirow{4}{*}{$(1500,1500,40)$}
 & Res & 8.06e-12 & 4.25e-03 & 1.94e-04 & 3.30e-03 \\
 & Vio & 1.30e-09 & 1.28e-14 & 1.66e-14 & 1.50e-05 \\
 & Iter & $9^{\mathrm{C}}$ & $300^{\mathrm{I}}$ & $67^{\mathrm{T}}$ & $300^{\mathrm{I}}$ \\
 & Time (s) & 3.440 & 28.649 & 120.000 & 54.228 \\
\midrule
\multirow{4}{*}{$(2000,2000,50)$}
 & Res & 5.23e-11 & 6.85e-03 & 1.56e-02 & 2.02e-03 \\
 & Vio & 7.86e-09 & 1.93e-14 & 4.16e-14 & 9.58e-06 \\
 & Iter & $10^{\mathrm{C}}$ & $300^{\mathrm{I}}$ & $52^{\mathrm{T}}$ & $300^{\mathrm{I}}$ \\
 & Time (s) & 6.938 & 59.219 & 120.000 & 118.851 \\
\midrule
\multirow{4}{*}{$(5000,5000,50)$}
 & Res & 1.33e-11 & 4.06e-03 & 1.65e-02 & 6.35e-03 \\
 & Vio & 1.90e-09 & 2.96e-14 & 4.47e-14 & 2.16e-05 \\
 & Iter & $10^{\mathrm{C}}$ & $300^{\mathrm{I}}$ & $47^{\mathrm{T}}$ & $227^{\mathrm{T}}$ \\
 & Time (s) & 55.960 & 398.310 & 600.000 & 600.000 \\
\bottomrule
\end{tabular}
\caption{The comparison between CDF-PGD, SD-RGD, SD-RTR, and ALM-PGD for spherical data fitting.}
\label{tab:scale}
\end{table}

\begin{figure}[htbp]
\centering
\includegraphics[width=\linewidth]{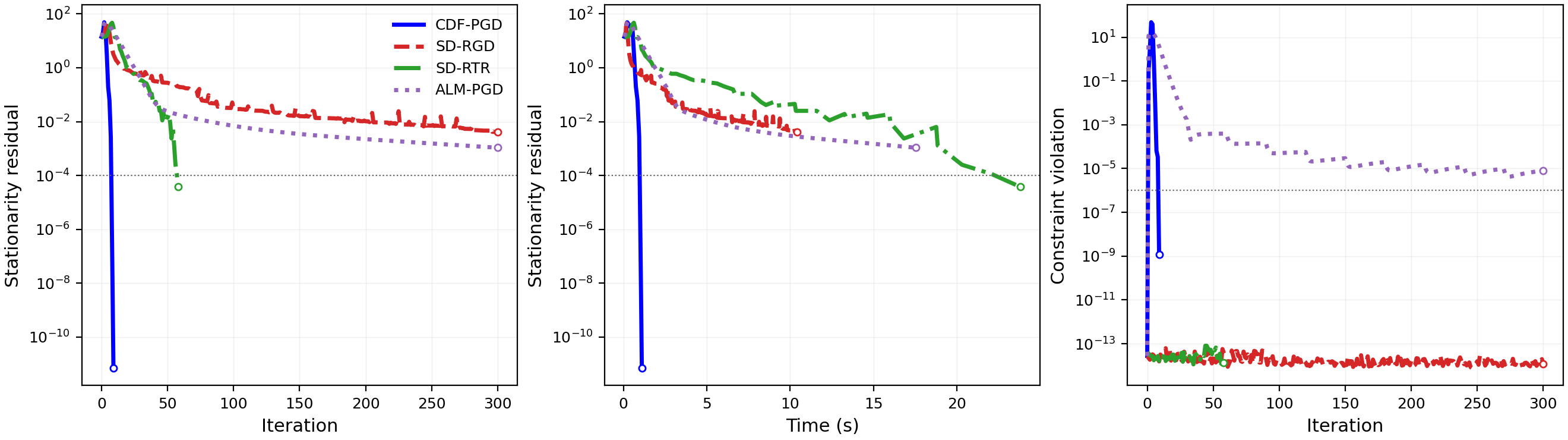}\par
\includegraphics[width=\linewidth]{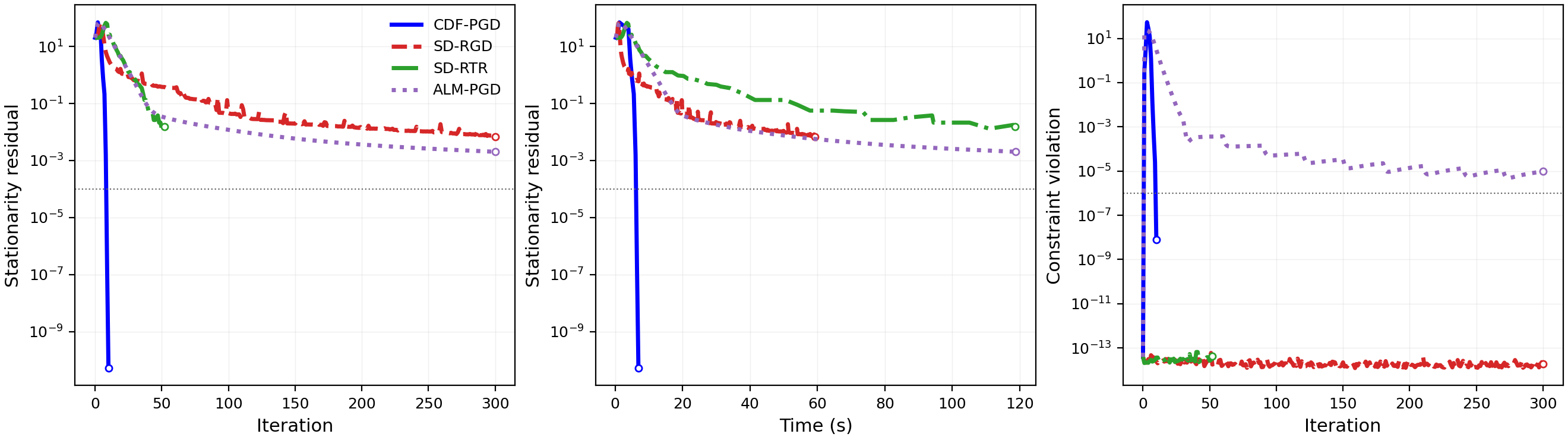}
\caption{The performance curves of CDF-PGD, SD-RGD, SD-RTR, and ALM-PGD for spherical data fitting with $(n,p,r)=(1000,1000,25)$ (top) and $(2000,2000,50)$ (bottom). From left to right: Res versus Iter, Res versus Time, and Vio versus Iter.}
\label{fig:conv-sphere}
\end{figure}

The numerical results are presented in Table \ref{tab:eq} and Table \ref{tab:scale}, and the performance curves for two representative instances are illustrated in Figure \ref{fig:conv-sphere}. These results illustrate that CDF-PGD satisfies the stopping criterion within $10$ iterations on all the test instances, and attains the smallest Res among all the compared methods. In contrast, the factorized formulations fail to satisfy the stopping criterion on all the test instances except for EQ2-SLSQP with $(n,p,r)=(50,50,5)$. In particular, EQ1-SLSQP and EQ2-SLSQP cannot complete a single iteration within the time limit when $(n,p,r)=(200,200,20)$. Moreover, as shown in Table \ref{tab:scale}, SD-RGD and ALM-PGD fail to satisfy the stopping criterion on all the test instances, and SD-RTR succeeds only on the two smallest instances. Although SD-RGD and SD-RTR keep Vio at the level of machine precision as feasible methods, the Vio of CDF-PGD in Table \ref{tab:scale} is also below $10^{-8}$, which is far below the required tolerance. Furthermore, on all the instances in Table \ref{tab:scale}, CDF-PGD requires less than one-seventh of the CPU time of each compared method. Overall, these results demonstrate the high efficiency of CDF-PGD, and show that the factorized formulations are impractical even for moderate-size problems.

\subsection{Graph Similarity Measuring}\label{subsec:graph}

In this subsection, we test the performance of CDF-PGD on the graph similarity measuring problem in Section \ref{sec:INTRO} with $\mathcal{L}(X):=\frac{AXB\tp+A\tp XB}{2\nnp{A}_2\nnp{B}_2}$, where $A\in\bb{R}^{n\times n}$ and $B\in\bb{R}^{p\times p}$ are the adjacency matrices of two directed graphs. In our numerical experiments, $A$ and $B$ are independently generated from directed Erd\H{o}s--R\'enyi graphs without self-loops, with edge probabilities $6/(n-1)$ and $6/(p-1)$, respectively. All the methods start from $X_0=\mathbf{1}_n\mathbf{1}_p\tp/\sqrt{np}$. The test instances, the iteration and time limits, and the settings of SLSQP and TC are the same as those in the spherical data fitting. For EQ2, the equality constraint reduces to $\nnp{U}_F^2=1$. In addition, since $f$ is unbounded from below, CDF-PGD accepts a trial point $Y$ in the line search only if it further satisfies $\frac{1}{2}\leq\nnp{Y}_F^2\leq\frac{3}{2}$.

\begin{table}[htbp]
\centering\small
\setlength{\tabcolsep}{3pt}
\renewcommand{\arraystretch}{0.8}
\begin{tabular}{@{}llrrrrr@{}}
\toprule
$(n,p,r)$ & Metric & CDF-PGD & EQ1-SLSQP & EQ1-TC & EQ2-SLSQP & EQ2-TC \\
\midrule
\multirow{4}{*}{$(50,50,5)$}
 & Res & 1.63e-05 & 7.79e-03 & 2.57e-02 & 6.72e-03 & 4.33e-02 \\
 & Vio & 1.80e-08 & 3.09e-11 & 1.13e-09 & 4.30e-08 & 1.48e-09 \\
 & Iter & $7^{\mathrm{C}}$ & $36^{\mathrm{A}}$ & $1000^{\mathrm{I}}$ & $1000^{\mathrm{I}}$ & $1000^{\mathrm{I}}$ \\
 & Time (s) & 0.015 & 0.393 & 3.192 & 10.690 & 3.338 \\
\midrule
\multirow{4}{*}{$(100,100,10)$}
 & Res & 8.58e-05 & 8.57e-03 & 7.68e-02 & 6.74e-03 & 8.33e-02 \\
 & Vio & 6.25e-07 & 1.05e-04 & 3.19e-09 & 9.88e-07 & 2.11e-09 \\
 & Iter & $7^{\mathrm{C}}$ & $185^{\mathrm{T}}$ & $824^{\mathrm{T}}$ & $129^{\mathrm{T}}$ & $787^{\mathrm{T}}$ \\
 & Time (s) & 0.025 & 60.000 & 60.000 & 60.000 & 60.000 \\
\midrule
\multirow{4}{*}{$(200,200,20)$}
 & Res & 9.45e-05 & 5.01e-01 & 1.11e-01 & 5.01e-01 & 1.11e-01 \\
 & Vio & 6.69e-07 & 2.22e-16 & 6.79e-09 & 2.22e-16 & 5.52e-09 \\
 & Iter & $7^{\mathrm{C}}$ & $0^{\mathrm{T}}$ & $31^{\mathrm{T}}$ & $0^{\mathrm{T}}$ & $30^{\mathrm{T}}$ \\
 & Time (s) & 0.112 & 60.000 & 60.000 & 60.000 & 60.000 \\
\bottomrule
\end{tabular}
\caption{The comparison between CDF-PGD and the factorized formulations for graph similarity measuring.}
\label{tab:eq-graph}
\end{table}

\begin{table}[htbp]
\centering\small
\setlength{\tabcolsep}{3pt}
\renewcommand{\arraystretch}{0.8}
\begin{tabular}{@{}llrrrr@{}}
\toprule
$(n,p,r)$ & Metric & CDF-PGD & SD-RGD & SD-RTR & ALM-PGD \\
\midrule
\multirow{4}{*}{$(500,500,10)$}
 & Res & 3.80e-05 & 1.25e-02 & 9.57e-05 & 9.32e-05 \\
 & Vio & 1.42e-08 & 2.22e-16 & 1.11e-15 & 5.46e-07 \\
 & Iter & $8^{\mathrm{C}}$ & $300^{\mathrm{I}}$ & $58^{\mathrm{C}}$ & $69^{\mathrm{C}}$ \\
 & Time (s) & 0.530 & 12.715 & 21.597 & 3.384 \\
\midrule
\multirow{4}{*}{$(1000,1000,25)$}
 & Res & 2.65e-05 & 1.24e-02 & 1.55e-04 & 9.29e-05 \\
 & Vio & 8.55e-09 & 0.00e+00 & 2.44e-15 & 6.07e-07 \\
 & Iter & $8^{\mathrm{C}}$ & $300^{\mathrm{I}}$ & $54^{\mathrm{T}}$ & $70^{\mathrm{C}}$ \\
 & Time (s) & 2.123 & 53.005 & 120.000 & 13.614 \\
\midrule
\multirow{4}{*}{$(1500,1500,40)$}
 & Res & 2.08e-05 & 1.22e-02 & 6.49e-04 & 9.05e-05 \\
 & Vio & 5.48e-09 & 3.33e-16 & 6.66e-16 & 5.86e-07 \\
 & Iter & $8^{\mathrm{C}}$ & $264^{\mathrm{T}}$ & $35^{\mathrm{T}}$ & $70^{\mathrm{C}}$ \\
 & Time (s) & 5.158 & 120.000 & 120.000 & 38.198 \\
\midrule
\multirow{4}{*}{$(2000,2000,50)$}
 & Res & 2.75e-05 & 1.16e-02 & 1.26e-03 & 9.46e-05 \\
 & Vio & 8.83e-09 & 2.22e-16 & 1.33e-15 & 5.67e-07 \\
 & Iter & $8^{\mathrm{C}}$ & $132^{\mathrm{T}}$ & $28^{\mathrm{T}}$ & $69^{\mathrm{C}}$ \\
 & Time (s) & 10.796 & 120.000 & 120.000 & 70.938 \\
\midrule
\multirow{4}{*}{$(5000,5000,50)$}
 & Res & 2.02e-05 & 1.23e-02 & 2.66e-03 & 8.96e-05 \\
 & Vio & 5.61e-09 & 1.55e-15 & 9.99e-16 & 5.53e-07 \\
 & Iter & $8^{\mathrm{C}}$ & $91^{\mathrm{T}}$ & $24^{\mathrm{T}}$ & $71^{\mathrm{C}}$ \\
 & Time (s) & 78.487 & 600.000 & 600.000 & 517.658 \\
\bottomrule
\end{tabular}
\caption{The comparison between CDF-PGD, SD-RGD, SD-RTR, and ALM-PGD for graph similarity measuring.}
\label{tab:scale-graph}
\end{table}

\begin{figure}[htbp]
\centering
\includegraphics[width=\linewidth]{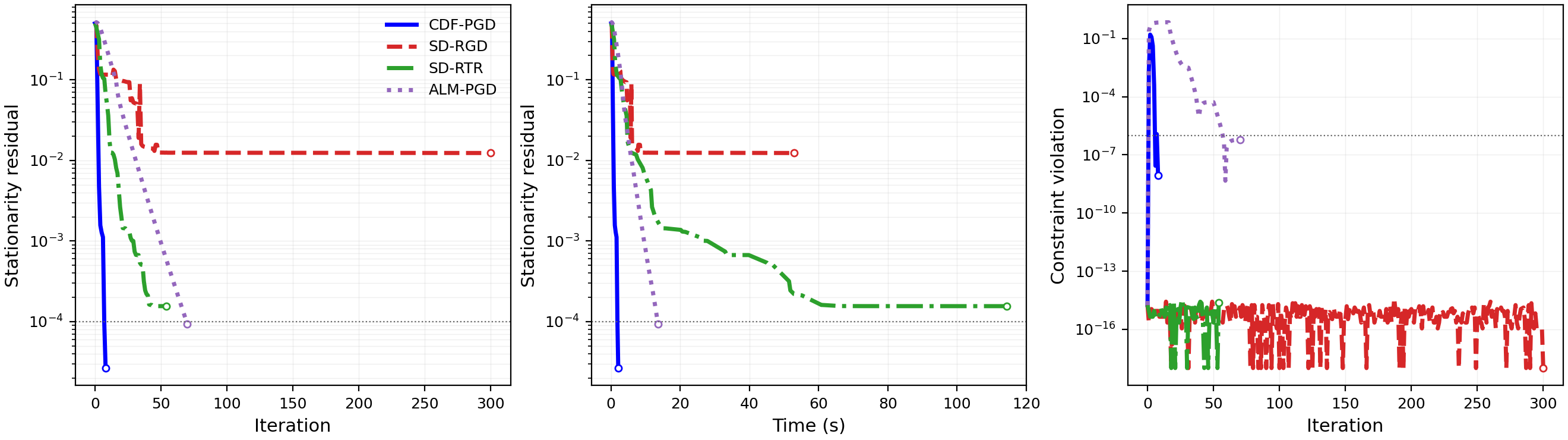}\par
\includegraphics[width=\linewidth]{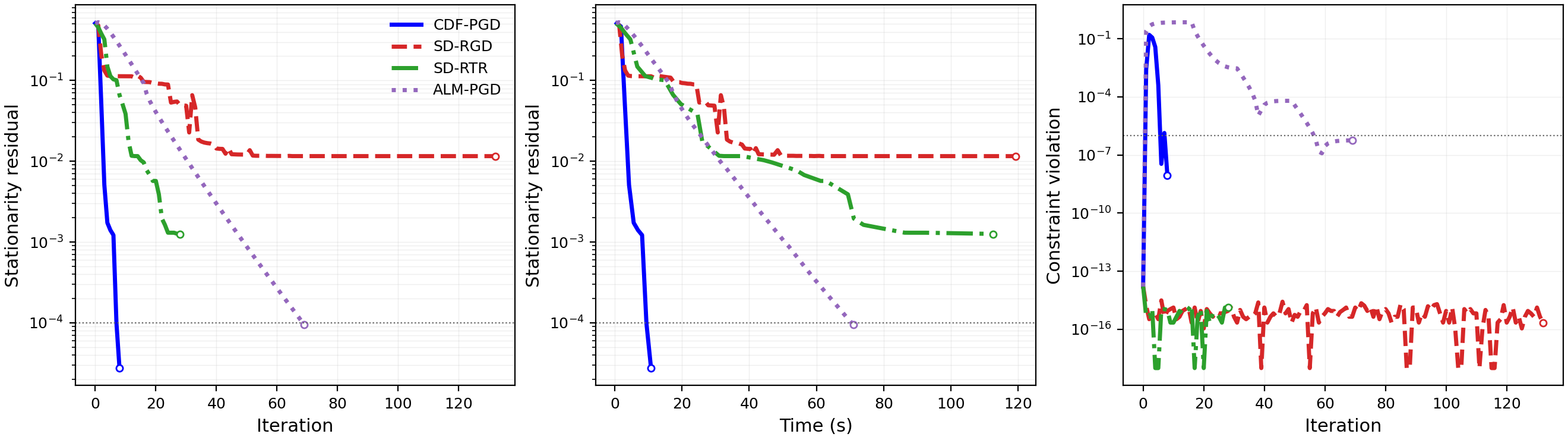}
\caption{The performance curves of CDF-PGD, SD-RGD, SD-RTR, and ALM-PGD for graph similarity measuring with $(n,p,r)=(1000,1000,25)$ (top) and $(2000,2000,50)$ (bottom). The panels are arranged as in Figure \ref{fig:conv-sphere}.}
\label{fig:conv-graph}
\end{figure}

The numerical results are presented in Table \ref{tab:eq-graph} and Table \ref{tab:scale-graph}, and the performance curves for two representative instances are illustrated in Figure \ref{fig:conv-graph}. Similar to the spherical data fitting, CDF-PGD satisfies the stopping criterion within $8$ iterations on all the test instances, while none of the factorized formulations satisfies it. Here EQ1-SLSQP with $(n,p,r)=(50,50,5)$ terminates by its own stopping criterion, but its Res is still of the order $10^{-3}$. Among SD-RGD, SD-RTR, and ALM-PGD, only ALM-PGD satisfies the stopping criterion on all the test instances. However, ALM-PGD requires around $70$ inner iterations, and its CPU time is about $6$ to $8$ times that of CDF-PGD. Moreover, SD-RTR succeeds only on the smallest instance, and SD-RGD fails on all the test instances. These results further demonstrate the efficiency of CDF-PGD for problems with orthogonally invariant constraints, which are exactly the problems that the SD framework is designed for.

\subsection{International Migration Stock Estimation}

In this subsection, we test the performance of CDF-PGD on the international migration stock estimation problem with the real data from the 2024 UN DESA International Migrant Stock dataset \cite{undesa2024migrant}. We form the destination--origin matrix $R\in\bb{R}^{233\times233}$ for both sexes, and let $b$ be the vector of destination totals. We randomly hold out $10\%$ of the positive entries of $R$ as the test set, and the remaining positive entries form the training set, which results in $8{,}138$ training entries and $904$ test entries. Let $M$ be the mask of the training set and $F:=b\mathbf{1}_p\tp/p$. We consider the following regularized model,
\[\bal
\min_{X\in\Rnp}\quad &\frac{1}{2}\|M\odot(X-R)\|_F^2+ \frac\lambda2\|(\mathbf1-M)\odot(X-F)\|_F^2\\
\text{s.t.}\quad &\rank{X}\leq r,\quad X\mathbf1_p=b.
\eal\]
Here the regularization term pulls the unobserved entries towards $F$, which distributes each destination total evenly over all the origins. Similar to Section \ref{sec:INTRO}, this model does not impose nonnegativity. For CDF-PGD, we adopt the constraint dissolving mapping for $X\mathbf{1}_p=b$ in Section \ref{sec:CDF}, set $r\in\{3,5,10\}$ and $\lambda=10$, and choose $X_0\in\Pi_{\X}\ssp{M\odot R}$.

\begin{sloppypar}
We compare CDF-PGD with IterativeSVD and SoftImpute in \texttt{fancyimpute} 0.7.0 \cite{fancyimpute}, where we reimplement these two methods with their singular value decompositions computed by LMSVD. Both methods are run with rank parameter $r$ and their default parameters and stopping criteria. It is worth mentioning that these two methods restore the training entries in their outputs, and hence the ranks of their outputs may exceed $r$. Moreover, the destination totals $b$ are only available to CDF-PGD.
\end{sloppypar}

The numerical results are presented in Table \ref{tab:migration}, where we report the RMSE and MAE on the test set, Iter, Time, the numerical rank of the output (Rank), and the relative row-sum violation RE $:=100\nnp{X\mathbf{1}_p-b}/\nnp{b}$ in percentage. These results show that CDF-PGD achieves the lowest RMSE and MAE for all the tested $r$, and its RMSE and MAE are almost insensitive to the choice of $r$. Moreover, the outputs of CDF-PGD strictly satisfy the rank constraint, and their RE is of the order $10^{-12}$. In contrast, the outputs of IterativeSVD and SoftImpute are of rank $231$, and their RE ranges from $30\%$ to $230\%$. That is, these two methods preserve neither the low-rank structure nor the row-sum constraints. Although CDF-PGD takes more CPU time than IterativeSVD and SoftImpute, its CPU time remains within $21$ seconds on all the test instances.

\begin{table}[!htbp]\centering
\small\setlength{\tabcolsep}{4pt}
\begin{tabular}{rlrrrrrr}
\toprule
$r$ & Algorithm & Test RMSE & Test MAE & Iter & Time (s) & Rank & RE (\%) \\
\midrule
3 & CDF-PGD & \textbf{152,025.78} & \textbf{28,542.08} & 1126 & 7.539 & 3 & 6.37e-12 \\
 & IterativeSVD & 265,070.59 & 52,552.39 & 148 & 1.722 & 231 & 2.30e+02 \\
 & SoftImpute & 218,531.04 & 45,903.32 & 281 & 3.065 & 231 & 1.50e+02 \\
\midrule
5 & CDF-PGD & \textbf{151,828.84} & \textbf{28,479.30} & 1178 & 9.976 & 5 & 9.17e-12 \\
 & IterativeSVD & 303,797.42 & 62,596.11 & 173 & 2.395 & 231 & 1.57e+02 \\
 & SoftImpute & 196,162.25 & 41,293.78 & 387 & 6.058 & 231 & 9.78e+01 \\
\midrule
10 & CDF-PGD & \textbf{151,975.40} & \textbf{28,629.98} & 1816 & 20.425 & 10 & 6.36e-12 \\
 & IterativeSVD & 197,428.52 & 54,436.92 & 175 & 3.794 & 231 & 6.53e+01 \\
 & SoftImpute & 161,219.93 & 37,761.04 & 461 & 14.804 & 231 & 3.02e+01 \\
\bottomrule
\end{tabular}
\caption{The comparison between CDF-PGD, IterativeSVD, and SoftImpute for international migration stock estimation.}
\label{tab:migration}
\end{table}

\subsection{Image Denoising}

In this subsection, we test the performance of CDF-PGD on the image denoising problem in Section \ref{sec:INTRO}. In our numerical experiments, the reference image is obtained by projecting the $256\times256$ Cameraman image onto $\bb{R}^{256\times256}_{\leq 50}$, and we set $r=50$. Then the corrupted image $I^{\mathrm{cor}}$ is generated by adding Gaussian noise with standard deviation $50$ (on the $[0,255]$ scale) to the reference image on one $40\times40$ square (Small), one $80\times80$ square (Large), or five $40\times40$ squares (Multiple), and the remaining pixels are regarded as the known clean pixels. For CDF-PGD, we set $\beta=10^4$ and $\sigma=0.1$, and terminate it after $2000$ iterations. We compare CDF-PGD with NLM \cite{buades2005review} and BM3D \cite{dabov2007image}. For NLM, we set the patch size to $7$, the search distance to $11$, and the filtering parameter to $40$. For BM3D, we set the noise level to $50/255$ on the images normalized to $[0,1]$. Both methods are applied to the same corrupted images, and the known clean pixels are restored after filtering.

\begin{figure}[!ht]
\centering
\includegraphics[width=.8\linewidth]{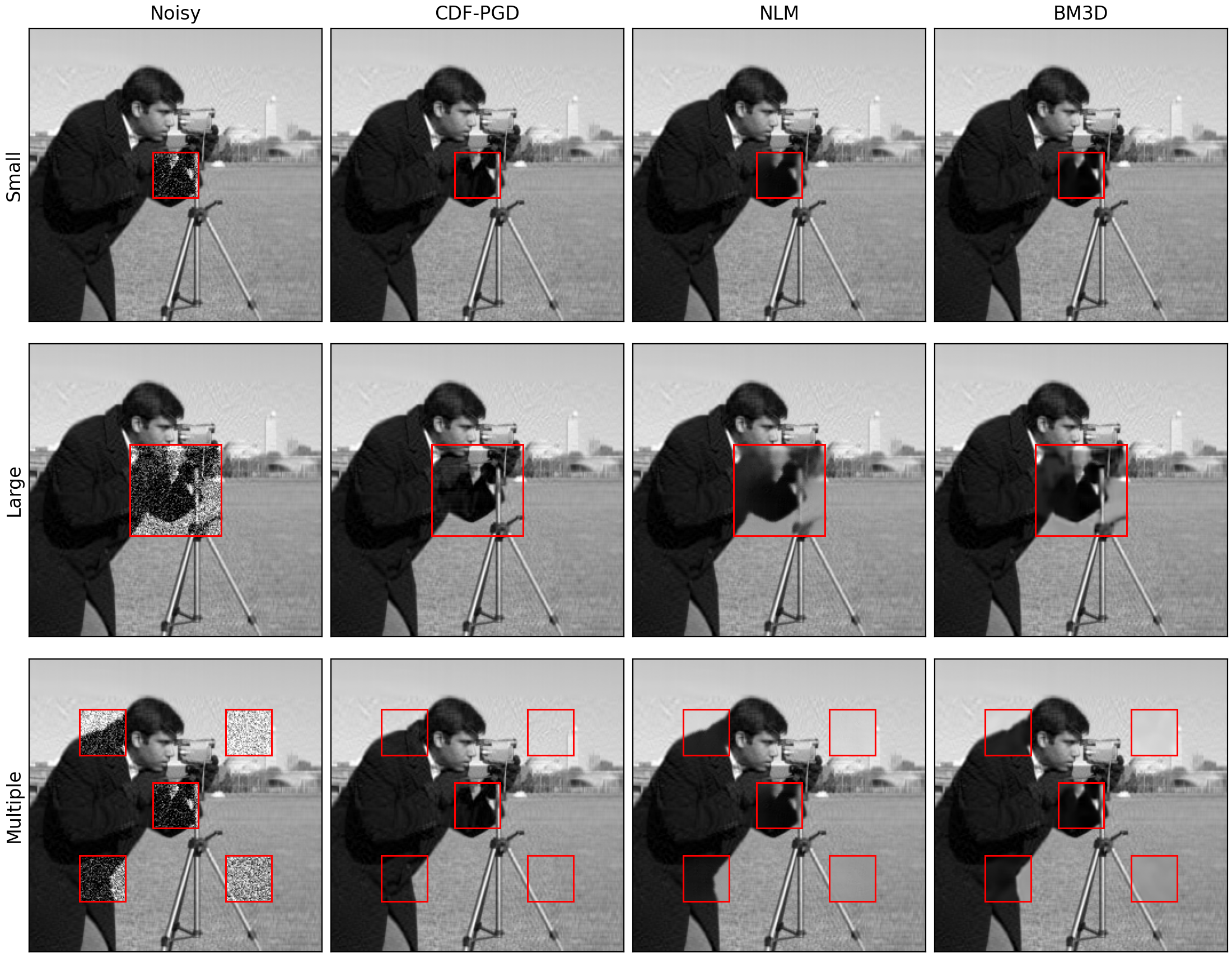}
\caption{The denoising results for the small, large, and multiple corrupted regions (from top to bottom). From left to right: the noisy image, and the images obtained by CDF-PGD, NLM, and BM3D. The corrupted regions are marked by red rectangles.}
\label{fig:denoising-effect}
\end{figure}

The numerical results are presented in Table \ref{tab:image_denoising_results}, and the denoised images are displayed in Figure \ref{fig:denoising-effect}. These results show that CDF-PGD achieves a PSNR higher than those of NLM and BM3D by more than $9$ dB on all the test instances. This is because CDF-PGD exploits the low-rank structure of the image together with the known clean pixels through the equality constraints, while NLM and BM3D do not take the low-rank structure into account. Moreover, the outputs of CDF-PGD are of rank $50$, and their RMSE on the known clean pixels is below $10^{-4}$, which shows that the equality constraints are satisfied with high accuracy.

\begin{table}[htbp]
\centering\small
\setlength{\tabcolsep}{4pt}
\begin{tabular}{lrrrrr}
\toprule
Region & Noisy & CDF-PGD & NLM & BM3D & CDF clean RMSE \\
\midrule
Small & 14.24 & \textbf{51.28} & 21.66 & 26.02 & 1.405e-05 \\
Large & 14.12 & \textbf{34.32} & 21.83 & 25.07 & 7.281e-05 \\
Multiple & 14.21 & \textbf{44.24} & 25.99 & 29.12 & 4.670e-05 \\
\bottomrule
\end{tabular}
\caption{The PSNR (dB) on the corrupted pixels for image denoising, together with the RMSE of CDF-PGD on the known clean pixels (CDF clean RMSE, on the $[0,1]$ scale).}
\label{tab:image_denoising_results}
\end{table}

\section{Conclusion}\label{sec:CON}

This paper proposes an extension of the constraint dissolving approach for addressing coupled bounded-rank and equality constraints within optimization problems. The present study overcomes critical limitations inherent in existing methodologies through several contributions.

First, we have made a theoretical contribution by introducing a novel construction for constraint dissolving mappings, which enables their extension from convex sets to nonconvex bounded-rank sets. This advancement substantially expands the application scope of constraint dissolving techniques and supports the handling of nonconvex feasible regions. Second, under the stated assumptions and for a sufficiently large penalty parameter, this construction allows the transformation of coupled bounded-rank optimization problems into pure bounded-rank formulations while preserving P-stationarity within the prescribed compact set. The explicit constructions presented in Section \ref{sec:CDF} for these constraint types facilitate direct application of our framework. Third, we develop a comprehensive algorithmic framework based on the nonmonotonic projected gradient descent method and conduct rigorous convergence analysis. We prove that, under the stated assumptions, every accumulation point of the exact-projection PGD sequence is P-stationary for the constraint dissolving problem. Numerical experiments demonstrate the practical performance of the proposed approach. In comparison with methods such as the SD framework, our CDF-PGD algorithm exhibits competitive computational efficiency and convergence performance on the tested problems, while allowing equality constraints without orthogonal invariance.

The contributions in this paper present several promising avenues for future research. First, the development of constraint dissolving formulations for problems incorporating additional constraints, such as bounded-rank constraint coupled with both equality and nonnegative constraints, represents a valuable direction. Second, exploring adaptive strategies for penalty parameter selection can improve the robustness and usability of the method, thereby minimizing the requirement for manual parameter tuning. Third, integrating constraint-dissolving techniques with other optimization paradigms, such as stochastic optimization and distributed optimization, has the potential to broaden the application scope of the proposed approach.

\bibliographystyle{plain}
\bibliography{ref}

\section*{Statements and Declarations}

\paragraph{Data availability}
The synthetic data are generated by the accompanying experiment scripts. The denoising input is derived from the camera image distributed with scikit-image. A processed international migration input reconstructed from a public mirror of the UN DESA 2024 data.

\paragraph{Code availability}
The source code for CDF-PGD, the comparison methods, and the numerical experiments is available at \url{https://github.com/wangjiaqi-amss/cdf-pgd}.

\end{document}